\documentclass[a4paper,11pt]{article}

\newcommand{\TITLE}{Optimal Ordering of Distance Constraints in the Discretizable Molecular Distance Geometry Problem}
\newcommand{\TITLERUNNING}{Optimal Ordering of Distance Constraints in the DMDGP}
\newcommand{\KEYWORDS}{distance geometry \sep discretizable molecular distance geometry problem \sep interval ordering problem \sep dynamic programming}

\newcommand{\FUNDINGSHORT}{This work was supported by the Brazilian research agencies CNPq and FAPESP.}
\newcommand{\COMPETINGINTERESTS}{The authors declare that they have no known competing financial interests or personal relationships that could have appeared to influence the work reported in this paper.}
\newcommand{\AIDECLARATION}{During the preparation of this work, the authors used Claude (Anthropic) to revise the text. After using this tool, the authors reviewed and edited the content and take full responsibility for it.}

\usepackage[
a4paper,
top=2.0cm,
bottom=2.0cm,
left=2.0cm,
right=2.0cm,
headheight=15pt,
headsep=0.8cm,
footskip=1.2cm
]{geometry}

\usepackage{setspace}
\usepackage[numbers]{natbib}

\usepackage{amsmath,amssymb,amsfonts}
\usepackage{amsthm}
\usepackage{algorithm}
\usepackage{algorithmicx}
\usepackage{algpseudocode}

\theoremstyle{plain}
\newtheorem{theorem}{Theorem}
\newtheorem{proposition}{Proposition}
\newtheorem{lemma}{Lemma}
\newtheorem{corollary}{Corollary}

\theoremstyle{definition}
\newtheorem{definition}{Definition}

\theoremstyle{remark}

\newcommand{\algorithmicinput}{\textbf{Input:}}
\newcommand{\algorithmicouinput}{\textbf{Output:}}
\algrenewcommand\algorithmicrequire{\algorithmicinput}
\algrenewcommand\algorithmicensure{\algorithmicouinput}

\usepackage{graphicx}
\usepackage{booktabs}
\usepackage{multirow}
\usepackage{array}
\usepackage{textcomp}
\usepackage{indentfirst}
\usepackage{xcolor}

\usepackage{tikz}
\usetikzlibrary{calc}

\definecolor{figblue}{HTML}{3A6EA5}
\definecolor{figred}{HTML}{C8553D}
\definecolor{figgreen}{HTML}{2E8B6E}
\definecolor{figgray}{HTML}{555555}
\definecolor{figlightgray}{HTML}{C4C4C4}
\colorlet{figlabelgray}{figgray}

\tikzset{
	vertex/.style={circle, fill=#1, draw=white, line width=0.7pt,
		inner sep=0pt, minimum size=6pt},
	vertex/.default=figgray,
	chain/.style={line width=1.5pt, line cap=round, line join=round, draw=#1},
	cell/.style={draw=#1, fill=#1!35, line width=0.6pt, rounded corners=1.2pt},
}

\usepackage{hyperref}

\hypersetup{
	pdftitle={\TITLERUNNING},
	colorlinks=true,
	linkcolor=black,
	citecolor=black,
	urlcolor=black,
	hypertexnames=false
}

\newcommand{\doi}[1]{doi: \href{https://doi.org/#1}{\nolinkurl{#1}}}

\newcommand{\sep}{\unskip; }

\title{\TITLE}

\author{%
	Michael Souza%
	\thanks{Department of Statistics and Applied Mathematics, Federal University of Cear\'a, 60440-900 Fortaleza, CE, Brazil. Corresponding author.\
		{\tt michael@ufc.br}}%
	\and
	Wagner da Rocha%
	\thanks{Institute of Mathematics, Statistics and Scientific Computing (IMECC), University of Campinas, 13081-970 Campinas, SP, Brazil.\
		{\tt wdarocha@ime.unicamp.br}}%
	\and
	Carlile Lavor%
	\thanks{Institute of Mathematics, Statistics and Scientific Computing (IMECC), University of Campinas, 13081-970 Campinas, SP, Brazil.\
		{\tt clavor@unicamp.br}}%
}

\date{\today}

\begin{document}

\maketitle

\begin{abstract}
\noindent Nuclear magnetic resonance experiments provide information about distances between pairs of atoms in a protein. Reconstructing the three-dimensional structure of the protein involves finding atomic positions that satisfy the resulting distance constraints. Under a suitable atom ordering, this task becomes the Discretizable Molecular Distance Geometry Problem (DMDGP). For a fixed atom order, the Symmetry-Based Build-Up (SBBU) algorithm for the DMDGP can check a subset of these constraints, called \emph{pruning edges}, in any order without backtracking. Each pruning edge spans an interval of the molecular chain. Checking an edge fixes relative orientations within its interval and can reduce the work needed to check later edges.
In the classical Interval Ordering Problem, the cost of processing an interval depends only on the length of its uncovered part. In SBBU, the cost also depends on which relative orientations remain undetermined. We therefore allow the cost to depend on the uncovered subset itself and to vary across intervals.
Our dynamic programming algorithm orders $m$ pruning edges to minimize the number of atomic positions computed by trilateration. It requires $O(m^4)$ arithmetic operations and improves the previous $O(m^5)$ bound for a class of instances with a common cost function.

\end{abstract}

\noindent\textbf{Keywords:} \KEYWORDS.

\section{Introduction}\label{sec:introducao}

The reconstruction of molecular conformations from partial interatomic distance information is a central problem in structural biology \citep{crippen1988distance, wuthrich1989protein}. In proteins, covalent bond lengths and bond angles determine the distances between atoms separated by one or two bonds. Additional information about atoms that are far apart along the chain but close in space can be obtained from nuclear magnetic resonance (NMR) experiments \citep{liberti2014euclidean, wuthrich1989protein}. In the exact distance model considered here, each prescribed distance $d_{ij}$ imposes the constraint $\|x_i-x_j\|=d_{ij}$ on the atomic coordinates $x_i$ and $x_j$. Determining a molecular conformation therefore amounts to solving a system of nonlinear equations.

Under a suitable ordering of the atoms, the system admits a combinatorial formulation. Suppose that each atom, starting with the fourth, has known distances to its three immediate predecessors and that no three consecutive atoms are collinear. The three spheres centered at the predecessors with radii given by these distances intersect in at most two points. Once the first three atoms are fixed, the possible placements of the remaining atoms can be represented by a binary tree of depth at most $n-3$, with at most $2^{n-3}$ leaves for a molecule of $n$ atoms. Each leaf represents a candidate conformation, so the search space is finite but may grow exponentially with the number of atoms. This is the three-dimensional case of the \emph{Discretizable Molecular Distance Geometry Problem} (DMDGP), which is NP-hard \citep{lavor2012discretizable, saxe1979embeddability}.

In the usual graph representation of the DMDGP, vertices correspond to atoms and edges to pairs of atoms with known distances. Edges joining atoms at most three positions apart in the ordering are called \emph{discretization edges}. Their distances determine the candidate positions of successive atoms. The remaining edges, known as \emph{pruning edges}, allow us to discard branches that violate the corresponding distance constraints.

The classical \emph{Branch-and-Prune} (BP) algorithm \citep{lavor2012discretizable, liberti2008branch, liberti2014euclidean} explores this tree and checks each pruning edge as soon as both endpoints have been placed. The atom ordering determines whether the required discretization edges are present and how early the BP algorithm can discard infeasible branches. Finding suitable atom orderings has therefore received considerable attention \citep{cassioli2015discretization, lavor2012orders}.

The \emph{Symmetry-Based Build-Up} (SBBU) algorithm of \citet{goncalves2021new} exploits reflection symmetries of the DMDGP to process the pruning edges in any order, even when the atom order is fixed. The two possible positions of an atom lie on opposite sides of the plane determined by its three predecessors. Reflecting the relevant segment of the chain reverses the corresponding choices of side while preserving the distance between the endpoints of a pruning edge. It therefore suffices to record whether consecutive choices agree or differ. We call each such relation a \emph{link}.

When processing a pruning edge, the SBBU algorithm examines the possible assignments of its free links and determines their values from the prescribed distance. Subsequent edges involving these links require fewer assignments to be examined. By exploiting this property, the algorithm can avoid exploring large portions of the search tree. On protein instances, \citet{goncalves2021new} reported speedups of up to two orders of magnitude over the BP algorithm.

The computational effort of the SBBU algorithm is also sensitive to the order in which the pruning edges are processed. On randomly generated instances, \citet{souza2023ordered} found that the original order of the SBBU algorithm, hereafter referred to as the \emph{natural ordering}, required up to approximately 6,500 times as many assignments as an optimal order under their cost model. They formulated the choice of this order as an ordered covering problem and proposed a greedy heuristic. Later, \citet{souza2024branch} developed an exact \emph{branch-and-bound} algorithm and showed that this heuristic stays close to the optimum on protein instances. Both works measure the cost of an order by the number of assignments tested.

Since each pruning edge involves the links of a contiguous segment of atoms, it can be represented by an interval of integers. Motivated by the same application, \citet{durr2012interval} introduced the \emph{Interval Ordering Problem} (IOP). In the IOP, intervals are processed sequentially. The portion of an interval that remains uncovered when it is processed is called its \emph{exposed part}. All intervals share a common cost function $f$ of the length of this part, a setting we refer to as \emph{homogeneous}. In the SBBU algorithm, each free link admits two possible values. An interval with $k$ free links therefore admits $2^k$ assignments. Counting these assignments as a measure of computational effort, as in \citet{souza2023ordered} and \citet{souza2024branch}, yields an instance of the IOP with cost function $f(k)=2^k$.

\citet{durr2012interval} established NP-hardness for the general problem and obtained polynomial-time algorithms for particular classes of intervals. More recently, \citet{pawlowski2026computational} identified conditions on the cost function that guarantee polynomial-time solvability for arbitrary interval families. These conditions concern the additional cost of processing an interval beyond the cost incurred when it is already fully covered. In particular, polynomial-time solvability follows when this additional cost is subadditive or superadditive. This result settles the previously open case of the homogeneous IOP with cost function $f(k)=2^k$.

Two pruning edges with the same number of free links may require different amounts of computational work, even when they span segments of the same length. To see why, consider how the SBBU algorithm evaluates the assignments. Each assignment requires computing successive atomic positions along the segment. Assignments that agree on an initial sequence of links share the corresponding atomic positions. A depth-first search can reuse these positions up to the first link at which the assignments differ. The number of trilaterations therefore depends on both the number and the locations of the free links.

To account for this dependence on position, we introduce the \emph{Heterogeneous Interval Ordering Problem} (HIOP), in which each interval has its own cost function defined on subsets of that interval. The IOP is recovered when all intervals share a common cost function that depends only on the length of the exposed part.

In the HIOP, the relative costs of two nested intervals become relevant. Suppose that these intervals are processed consecutively after an arbitrary sequence of earlier intervals. If processing the smaller interval first never increases their combined cost, we say that the cost functions satisfy \emph{nested superadditivity}. Under this condition, we can solve the HIOP by dynamic programming (DP). The costs of the depth-first search used in the SBBU algorithm satisfy this condition.

Our main contributions are as follows.

\begin{enumerate}
	\item \textbf{A faster algorithm.} For the homogeneous superadditive case of the IOP, we improve the running time bound of \citet{pawlowski2026computational} from $O(m^5)$ to $O(m^4)$, assuming constant-time cost evaluations. The improvement follows from reusing intermediate results across subproblems, eliminating the need to examine all $m$ intervals for each candidate transition. Our DP algorithm also applies to the HIOP under nested superadditivity. For $m$ intervals, it requires $O(m^4)$ elementary operations and $O(m^3)$ cost evaluations (Sections~\ref{sec:pd} and~\ref{sec:tratabilidade}).
	\item \textbf{Nested superadditivity.} We extend the homogeneous superadditive case of \citet{pawlowski2026computational} to interval-specific cost functions defined on sets. The extension also accommodates real intervals. The homogeneous subadditive case follows from a different argument \citep{pawlowski2026computational} and is beyond the scope of this work. For nondecreasing costs, we further characterize the weakest condition on individual pairs of nested intervals that guarantees the existence of an optimal order respecting all inclusion relations. This property allows us to restrict the number of possibilities examined by the DP algorithm (Section~\ref{sec:tratabilidade} and Proposition~\ref{prp:necessidade}).
	\item \textbf{NP-completeness without the condition.} The decision version of the HIOP is NP-complete even when all cost functions are positive rational multiples of $x^2$ and hence individually superadditive (Section~\ref{sec:dificuldade}).
	\item \textbf{Application to the SBBU algorithm.} We derive an exact expression for the number of $K$-laterations performed by the depth-first search of the SBBU algorithm (Section~\ref{sec:busca}) and prove that the resulting cost functions satisfy nested superadditivity (Proposition~\ref{prp:sbbu-custo}). This yields a polynomial-time algorithm for computing an optimal order of the pruning edges (Corollary~\ref{cor:sbbu}). On protein instances, the orders of pruning edges proposed in the literature can cost more than 26 times as much as the optimal order (Section~\ref{sec:exemplos}).
\end{enumerate}

Section~\ref{sec:sbbu} establishes the connection between pruning edges and intervals and derives the corresponding cost functions. Section~\ref{sec:hio} introduces the HIOP and nested superadditivity. Sections~\ref{sec:pd} and~\ref{sec:tratabilidade} develop the DP algorithm, establish its complexity, and apply it to the ordering of pruning edges. Section~\ref{sec:dificuldade} presents the NP-completeness result, followed by the computational experiments in Section~\ref{sec:exemplos} and concluding remarks in Section~\ref{sec:conclusao}.

\section{Ordering the pruning edges}\label{sec:sbbu}

Each pruning edge involves a sequence of consecutive links, some of which may already have been fixed by earlier checks. We show how the locations of the remaining free links determine the computational cost of a depth-first search and, consequently, how the order of the pruning edges affects the total effort.

\subsection{Discretization}\label{sec:dmdgp}

The DMDGP is a special case of the Distance Geometry Problem (DGP). In both problems we take the dimension $K$ of the ambient space to be fixed.

\begin{definition}\label{def:dgp}
	Let $K$ be a positive integer and $G=(V,E,d)$ a simple undirected graph, where $d:E\to\mathbb{R}_+$ assigns a distance to each edge. The \emph{Distance Geometry Problem} (DGP) is to find a \emph{realization} $x:V\to\mathbb{R}^K$ such that $\|x_u-x_v\|=d_{uv}$ for every edge $\{u,v\}\in E$, where $\|\cdot\|$ is the Euclidean norm.
\end{definition}

When the vertices of the DGP \citep{crippen1988distance, liberti2014euclidean} admit a suitable order, the problem becomes discrete. Molecular chains, such as proteins, motivate this case.

\begin{definition}\label{def:dmdgp}
	The \emph{Discretizable Molecular Distance Geometry Problem} (DMDGP) \citep{lavor2012discretizable, liberti2014euclidean} is the restriction of the DGP to instances admitting a vertex ordering $(v_1,\ldots,v_n)$ with the following properties.
	\begin{enumerate}
		\item The first $K$ vertices form a clique.
		\item Each vertex $v_i$, with $i>K$, is adjacent to its $K$ immediate predecessors.
		\item For every $i>K$, the distances among these predecessors determine a simplex of positive $(K-1)$-dimensional volume.
	\end{enumerate}
\end{definition}

The DMDGP is NP-hard even for $K=3$ \citep{lavor2012discretizable}, and so is the DGP, which contains it as a special case. The edges of the initial clique and those joining each subsequent vertex to its $K$ immediate predecessors form the set of \emph{discretization edges}
\begin{equation*}
	E_D=\{\{v_i,v_j\}\in E:|j-i|\le K\}.
\end{equation*}

We fix a realization of the initial clique. For each subsequent vertex, its $K$ immediate predecessors determine a unique hyperplane because their simplex has positive $(K-1)$-dimensional volume. The possible positions lie in the intersection of $K$ spheres centered at these predecessors, which contains at most two points \citep{coope2000reliable}. We assume that for each $i>K$ there is a point outside this hyperplane at the prescribed distances from all $K$ predecessors. Its reflection across the hyperplane has the same distances, so the spheres intersect in exactly two distinct points. We call the computation of one of these points from the $K$ distances to the predecessors a \emph{$K$-lateration}. For $K=3$, it is the usual trilateration.

We encode the choice between the two points by an \emph{orientation bit} $\xi_i$, which indicates on which side of the hyperplane of the predecessors $x_i$ lies. The sign of a determinant gives this side:
\begin{equation}\label{eq:bit-orientacao}
	\xi_i=\begin{cases}0, & \det\bigl[x_{i-K+1}-x_{i-K},\ldots,x_i-x_{i-K}\bigr]>0,\\ 1, & \det\bigl[x_{i-K+1}-x_{i-K},\ldots,x_i-x_{i-K}\bigr]<0.\end{cases}
\end{equation}
A reflection changes the sign of this determinant and complements the bit. Without further distances, the bits $\xi_{K+1},\ldots,\xi_n$ are independent and produce $2^{n-K}$ realizations.

\subsection{Links and intervals}\label{sec:arestas-poda}

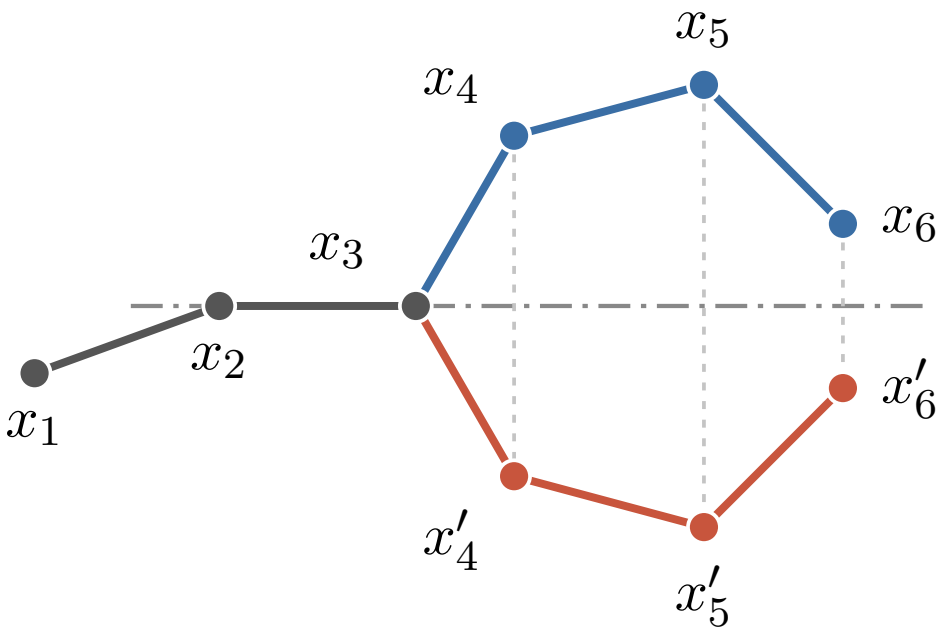
\begin{figure}[!htp]
	\centering
	\begin{tikzpicture}[x=1.3cm, y=1.3cm]
		\coordinate (v1) at ({cos(200)}, {sin(200)});
		\coordinate (v2) at (0, 0);
		\coordinate (v3) at (1, 0);
		\coordinate (v4) at ($(v3)+({cos(60)}, {sin(60)})$);
		\coordinate (v5) at ($(v4)+({cos(15)}, {sin(15)})$);
		\coordinate (v6) at ($(v5)+({cos(-45)}, {sin(-45)})$);
		\foreach \i in {4,5,6} {
			\coordinate (foot\i) at ($(v2)!(v\i)!(v3)$);
			\coordinate (r\i) at ($(v\i)!2!(foot\i)$);
		}
		\draw[figgray!70, line width=0.8pt, dash pattern=on 6pt off 2pt on 1pt off 2pt]
			($(v2)!-0.45!(v3)$) -- ($(v2)!3.6!(v3)$);
		\foreach \i in {4,5,6}
			\draw[figlightgray, line width=0.7pt, dash pattern=on 1.5pt off 2pt]
				(v\i) -- (r\i);
		\draw[chain=figgray] (v1) -- (v2) -- (v3);
		\draw[chain=figblue] (v3) -- (v4) -- (v5) -- (v6);
		\draw[chain=figred] (v3) -- (r4) -- (r5) -- (r6);
		\node[vertex, label=below:$x_1$] at (v1) {};
		\node[vertex, label=below:$x_2$] at (v2) {};
		\node[vertex, label={[xshift=-3pt, yshift=1pt]above left:$x_3$}] at (v3) {};
		\node[vertex=figblue, label=above left:$x_4$] at (v4) {};
		\node[vertex=figblue, label=above:$x_5$] at (v5) {};
		\node[vertex=figblue, label=right:$x_6$] at (v6) {};
		\node[vertex=figred, label=below left:$x'_4$] at (r4) {};
		\node[vertex=figred, label=below:$x'_5$] at (r5) {};
		\node[vertex=figred, label=right:$x'_6$] at (r6) {};
	\end{tikzpicture}
	\caption{\label{fig:reflexao}Partial reflection in the planar case $K=2$. Reflecting the positions $(x_4,x_5,x_6)$ across the line through $x_2$ and $x_3$ yields the reflected positions $(x'_4,x'_5,x'_6)$. The two realizations are associated with the complementary patterns $\xi$ and $\bar\xi$ of the edge $\{v_2,v_6\}$. The initial positions $(x_1,x_2,x_3)$ remain unchanged, and the dashed segments join the pairs of positions that correspond under the reflection.}
\end{figure}

The remaining edges, $E_P=E\setminus E_D$, are the \emph{pruning edges}. They do not take part in generating the coordinates, but each $e=\{v_i,v_j\}\in E_P$, with $i<j$, discards the realizations that violate its distance $d_{ij}$. Once the coordinates of $v_1,\ldots,v_{i+K-1}$ are fixed, the distance between $v_i$ and $v_j$ depends only on the local bit pattern $\xi=(\xi_{i+K},\ldots,\xi_j)$. Flipping all of these bits, which gives the complementary pattern $\bar\xi$, reflects $x_{i+K},\ldots,x_j$ across the hyperplane through $x_i,\ldots,x_{i+K-1}$. Since reflections preserve distances, complementary patterns give the same distance between $v_i$ and $v_j$, as Figure~\ref{fig:reflexao} illustrates for $K=2$.

The distance between the endpoints of a pruning edge therefore depends only on the relative orientations of consecutive steps. We encode these orientations by the binary variables
\begin{equation}\label{eq:vinculos}
	s_t=\xi_t\oplus\xi_{t+1},\qquad t=K+1,\ldots,n-1,
\end{equation}
where $\oplus$ denotes addition modulo 2. We call $s_t$ a \emph{link}. It equals 0 when $\xi_t$ and $\xi_{t+1}$ are equal and 1 when they differ. Complementing all bits changes no link. Thus, each link vector corresponds to exactly two bit vectors, each the complement of the other. The distance between $v_i$ and $v_j$ depends only on the links $s_{i+K},\ldots,s_{j-1}$. The indices of these links form the integer interval
\begin{equation}\label{eq:intervalo-aresta}
	J_e=[i+K,\,j)=\{i+K,\ldots,j-1\}.
\end{equation}

To evaluate a link assignment, we first fix a local reference frame for the vertices $v_i,\ldots,v_{i+K-1}$, which we call the \emph{support vertices}. Since complementary bit patterns yield the same endpoint distance, we may set $\xi_{i+K}=0$ and recover the remaining orientation bits recursively from $\xi_{t+1}=\xi_t\oplus s_t$. We assume that the instance is feasible and that the distances are exact. We further assume that, for each pruning edge, exactly one assignment of the links in $J_e$ satisfies the prescribed distance $d_{ij}$. For related genericity results on endpoint distances and partial reflections, see \citet{liberti2011number}. Under these assumptions, the prescribed distance $d_{ij}$ uniquely determines the values of all links in $J_e$. Once the edge has been checked, these values remain fixed throughout the subsequent search. The ordering algorithm uses only the resulting link intervals.

We express the SBBU algorithm of \citet{goncalves2021new} in terms of the links defined above. The algorithm can check the pruning edges in any order. We number these edges as $E_P=\{e_1,\ldots,e_m\}$, with $m=|E_P|$, and write $J_r$ for the interval $J_{e_r}$. An order is a permutation $\pi$ of $\{1,\ldots,m\}$, and we write $s\prec_\pi r$ when $e_s$ comes before $e_r$ in $\pi$. When the algorithm reaches the edge $e_r$, some of the links of $J_r$ may already have been fixed by the edges checked earlier. The remaining links are still free, and we say that they are \emph{exposed}. They form the exposed part of $e_r$, defined by
\begin{equation}\label{eq:parte-exposta}
	U_r(\pi)=J_r\setminus\bigcup_{s\prec_\pi r}J_s.
\end{equation}

Checking $e_r$ fixes the values of all exposed links in $U_r(\pi)$, so that $J_r$ becomes fully covered. The set of links covered by this operation depends exclusively on the interval $J_r$ and the preceding intervals, independently of the values assigned to the links. In the search for all solutions, we consider a complete enumeration of the $2^{|U_r(\pi)|}$ assignments of the exposed links associated with each edge $e_r$. The computational cost of this enumeration depends on how previously computed positions are reused. In the following subsection, we derive this cost for a depth-first search.

\subsection{Cost of an order}\label{sec:busca}

To examine an assignment of the exposed links, the SBBU algorithm places the vertices $v_{i+K},\ldots,v_j$ of the segment, with one $K$-lateration per vertex, and checks the distance between the endpoints. The position of $v_p$ depends only on the links of $[i+K,p)$, and assignments that agree on these links give $v_p$ the same position. For this reason, the algorithm traverses the assignments with a depth-first search over the exposed links. Whenever the value of a link changes, only the positions of subsequent vertices need to be recomputed. Reusing the remaining positions can substantially reduce the number of $K$-laterations required to examine all assignments. Algorithm~\ref{alg:sbbu} summarizes the process. In floating-point arithmetic, rounding errors may prevent the correct assignment from reproducing $d_{ij}$ exactly. Moreover, accepting the first assignment within a prescribed tolerance may lead to an incorrect choice. Our implementation therefore examines all assignments and selects the one with the smallest absolute distance error. Thus, the cost is always that of the complete tree, and it does not depend on which assignment is the correct one.

\begin{algorithm}[!htbp]
	\caption{\label{alg:sbbu}The SBBU algorithm with depth-first search}
	\begin{algorithmic}[1]
		\Require DMDGP instance $G$, dimension $K$, and order $\pi$ of the pruning edges $e_1,\ldots,e_m$
		\Ensure Assignment $\sigma$ of the links covered by the pruning edges
		\State $\sigma \gets \varnothing$
		\For{each index $r$ in the order $\pi$, with $e_r=\{v_i,v_j\}$ and $i<j$}
		\State Fix the reference frame of $v_i,\ldots,v_{i+K-1}$ and $\xi_{i+K}=0$
		\For{each assignment $\lambda$ of the links of $U_r(\pi)$, by depth-first search}
		\State Place $v_{i+K},\ldots,v_j$ with the links of $\sigma$ and $\lambda$ \Comment{recomputes only the vertices after the first changed link}
		\State Record the error $\bigl|\lVert x_j-x_i\rVert-d_{ij}\bigr|$
		\EndFor
		\State Select $\lambda^*$ of minimum error within tolerance or report failure if none exists
		\State $\sigma \gets \sigma \cup \lambda^*$
		\EndFor
		\State \Return $\sigma$
	\end{algorithmic}
\end{algorithm}

We count the work of an edge by the number of $K$-laterations. To do so, we write $J_r=[a_r,b_r)$, with $a_r=i+K$ and $b_r=j$, for the edge $e_r=\{v_i,v_j\}$. The vertices to be placed are $v_{a_r},\ldots,v_{b_r}$, and the position of $v_p$ depends only on the links of $[a_r,p)$. Let $U\subseteq J_r$ be the exposed part of the edge. In the search, each covered link already has a fixed value, and each exposed link splits the search into two branches. With the reuse of computed positions, $v_p$ is placed once for each assignment of the exposed links that precede it, which form the set $U\cap[a_r,p)$. Hence, $v_p$ is placed $2^{|U\cap[a_r,p)|}$ times. Summing over the vertices of the segment, the cost of the edge $e_r$ is
\begin{equation}\label{eq:custo-prefixos}
	f_r(U)=\sum_{p=a_r}^{b_r}2^{|U\cap[a_r,p)|}.
\end{equation}

\begin{figure}[!htp]
	\centering
	\tikzset{
		exposed/.style={line width=1.4pt, line cap=round, dash pattern=on 3pt off 2.5pt, draw=#1},
		covered/.style={line width=1.4pt, line cap=round, draw=#1},
	}
	\newcommand{\positions}{%
		\foreach \p [evaluate=\p as \n using int(\p + 4)] in {0,...,3}
			\node at (\p, -1.05) {$\n$};%
	}
	\begin{tikzpicture}[x=1.05cm, y=1.0cm]
		\begin{scope}
			\node[anchor=west] at (-0.4, 1.3) {(a) $U=\{4,5\}$};
			\foreach \y/\c in {0.5/figblue, -0.5/figred} {
				\draw[exposed=\c] (0, 0) -- (1, \y);
				\foreach \d in {0.25, -0.25} {
					\draw[exposed=\c] (1, \y) -- (2, \y + \d);
					\draw[covered=\c] (2, \y + \d) -- (3, \y + \d);
					\foreach \p in {2,3} \node[vertex=\c] at (\p, \y + \d) {};
				}
				\node[vertex=\c] at (1, \y) {};
			}
			\node[vertex] at (0, 0) {};
			\positions
			\node[anchor=east] at (-0.3, -1.05) {position};
			\node at (1.5, -1.8) {11 trilaterations};
		\end{scope}
		\begin{scope}[xshift=5.6cm]
			\node[anchor=west] at (-0.4, 1.3) {(b) $U'=\{4,6\}$};
			\foreach \y/\c in {0.5/figblue, -0.5/figred} {
				\draw[exposed=\c] (0, 0) -- (1, \y);
				\draw[covered=\c] (1, \y) -- (2, \y);
				\foreach \d in {0.25, -0.25} {
					\draw[exposed=\c] (2, \y) -- (3, \y + \d);
					\node[vertex=\c] at (3, \y + \d) {};
				}
				\foreach \p in {1,2} \node[vertex=\c] at (\p, \y) {};
			}
			\node[vertex] at (0, 0) {};
			\positions
			\node at (1.5, -1.8) {9 trilaterations};
		\end{scope}
		\begin{scope}[yshift=-2.35cm]
			\draw[exposed=figgray] (-1.4, 0) -- (-0.6, 0);
			\node[anchor=west] at (-0.5, 0) {exposed link};
			\draw[covered=figgray] (2.9, 0) -- (3.7, 0);
			\node[anchor=west] at (3.8, 0) {covered link};
			\node[vertex] at (7.3, 0) {};
			\node[anchor=west] at (7.5, 0) {trilateration};
		\end{scope}
	\end{tikzpicture}
	\caption{\label{fig:prefixos}Depth-first search on the edge $\{v_1,v_7\}$, with $K=3$ and link interval $J=[4,7)$, two of whose links are exposed. (a) When the exposed links are the first two, $U=\{4,5\}$, the search costs $1+2+4+4=11$ trilaterations. (b) When the covered link 5 separates the exposed ones, $U'=\{4,6\}$, the search does not split at it and costs $1+2+2+4=9$. The two panels have the same number of leaves, but they differ in the number of computed positions.}
\end{figure}
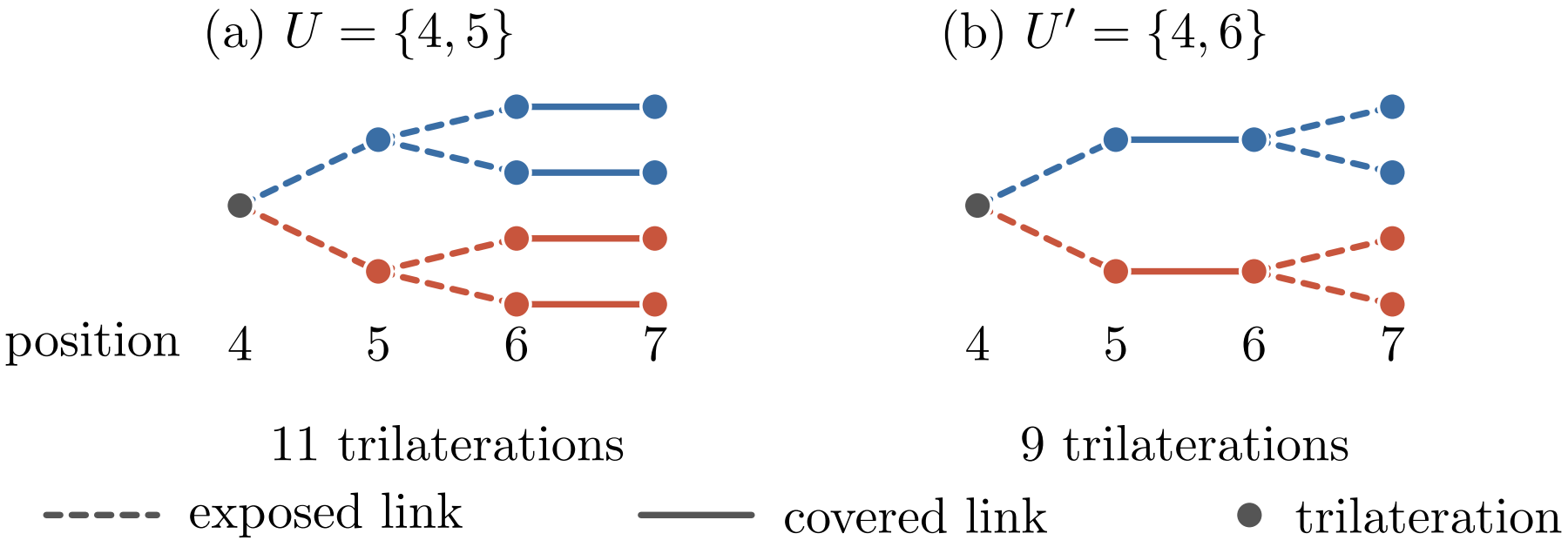

In particular, $f_r(U)\le(|J_r|+1)\,2^{|U|}$. An edge with no exposed links costs $f_r(\varnothing)=|J_r|+1$, since the SBBU algorithm still checks it, which confirms the assignment already fixed. The cost therefore depends on the position of the exposed links, and not only on how many there are. This dependence comes from the direction of the search, which the reference frame imposes. The positions start from the support vertices $v_i,\ldots,v_{i+K-1}$, at the beginning of the segment, and each vertex depends only on the links that precede it. An exposed link doubles the number of computations required for each subsequent vertex. Its contribution to the total cost is therefore greater near the beginning of the segment than near the end. Covered links do not split the search, even when they lie between two exposed links, as Figure~\ref{fig:prefixos} shows.

\begin{figure}[!htp]
	\centering
	\tikzset{
		edgeone/.style={cell=figblue},
		edgetwo/.style={cell=figred},
		edgethree/.style={cell=figgreen},
		by/.style={draw=#1, dashed, fill=#1!10, line width=0.5pt,
			rounded corners=1.2pt},
		byone/.style={by=figblue},
		bytwo/.style={by=figred},
		bythree/.style={by=figgreen},
		frame/.style={draw=figlightgray, line width=0.7pt, rounded corners=3pt},
		framebg/.style={frame},
		ftitle/.style={anchor=west, font=\small},
	}
	\newcommand{\cellh}{0.26}
	\newcommand{\cells}[3]{%
		\foreach \t in {#2}
			\path[#3] (\t+0.08, #1-\cellh) rectangle (\t+0.92, #1+\cellh);%
	}
	\newcommand{\row}[4]{%
		\node[anchor=east] at (3.9, #1) {$#2$};#3%
		\node[anchor=east] at (13.6, #1) {$#4$};}
	\newcommand{\order}[5]{%
		\begin{scope}[xshift=#1]
			\draw[frame] (2.2, -0.1) rectangle (14.0, 4.1);
			\node[ftitle] at (2.35, 3.5) {#2 order $#3$};
			\node[anchor=east, font=\small, text=figlabelgray] at (13.9, 3.5) {$W=#4$};
			#5
		\end{scope}}
	\begin{tikzpicture}[x=0.5cm, y=0.62cm]
		\draw[framebg] (2.2, 4.5) rectangle (26.0, 9.6);
		\node[ftitle] at (2.35, 9.0)
			{(a) Intervals of the edges $e_1$, $e_2$ and $e_3$};
		\begin{scope}[xshift=4.2cm]
			\foreach \r/\a/\b/\y/\c in {1/4/10/8/edgeone, 2/6/9/7.1/edgetwo,
				3/9/10/6.2/edgethree} {
				\pgfmathtruncatemacro{\open}{\b + 1}
				\node[anchor=east] at (3.9, \y) {$J_{\r}=[\a,\open)$};
				\cells{\y}{\a,...,\b}{\c}
			}
			\foreach \t in {4,...,10}
				\node[font=\small] at (\t + 0.5, 5.3) {$\t$};
			\node[font=\small, anchor=west] at (11.3, 5.3) {links};
		\end{scope}
		\order{0cm}{(b)}{e_1,e_2,e_3}{263}{%
			\row{2.6}{e_1}{\cells{2.6}{4,...,10}{edgeone}}{255}
			\row{1.6}{e_2}{\cells{1.6}{6,...,9}{byone}}{5}
			\row{0.6}{e_3}{\cells{0.6}{9,10}{byone}}{3}}
		\order{6.1cm}{(c)}{e_3,e_2,e_1}{57}{%
			\row{2.6}{e_3}{\cells{2.6}{9,10}{edgethree}}{7}
			\row{1.6}{e_2}{\cells{1.6}{6,7,8}{edgetwo}\cells{1.6}{9}{bythree}}{23}
			\row{0.6}{e_1}{\cells{0.6}{4,5}{edgeone}\cells{0.6}{6,7,8}{bytwo}%
				\cells{0.6}{9,10}{bythree}}{27}}
	\end{tikzpicture}
	\caption{\label{fig:ordem}Link intervals and the effect of the processing order in the case $K=3$. (a) The edges $e_1=\{v_1,v_{11}\}$, $e_2=\{v_3,v_{10}\}$ and $e_3=\{v_6,v_{11}\}$ induce the intervals $J_1=[4,11)$, $J_2=[6,10)$ and $J_3=[9,11)$. (b) In the order $e_1,e_2,e_3$, the edges find 7, 0 and 0 exposed links and cost $255$, $5$ and $3$ trilaterations, for a total of $263$. (c) In the order $e_3,e_2,e_1$, they find 2, 3 and 2 exposed links and cost $7$, $23$ and $27$, for a total of $57$. The links already covered are drawn dashed, in the color of the edge that covered them.}
\end{figure}
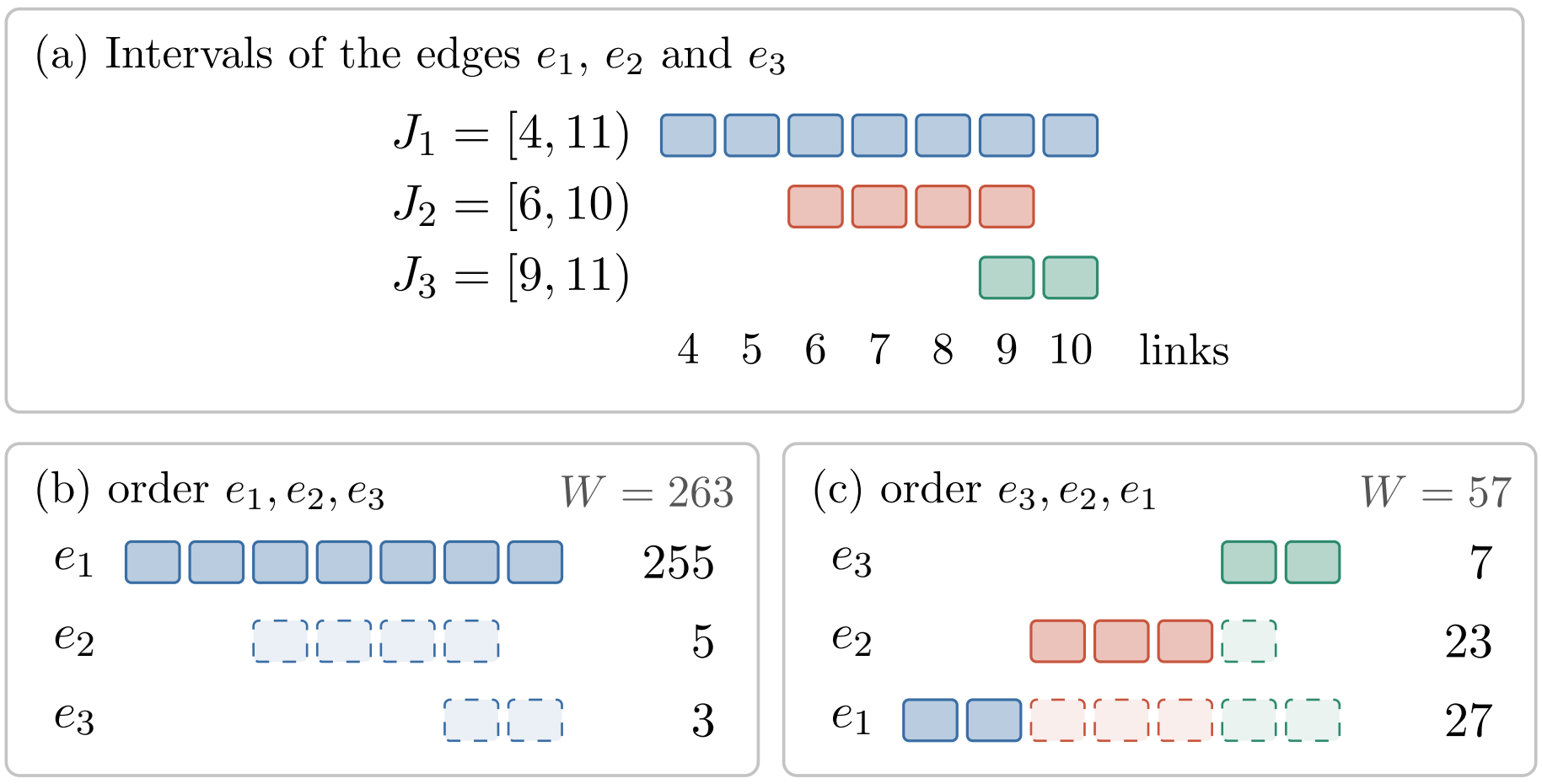

For a given order $\pi$, the cost of processing edge $e_r$ is $f_r(U_r(\pi))$. Summing these contributions over all pruning edges yields
\begin{equation}\label{eq:custo-ordem}
	W(\pi)=\sum_{r=1}^m f_r\bigl(U_r(\pi)\bigr).
\end{equation}
Figure~\ref{fig:ordem} illustrates the effect of the order for $K=3$, with the edges $e_1=\{v_1,v_{11}\}$, $e_2=\{v_3,v_{10}\}$ and $e_3=\{v_6,v_{11}\}$, whose intervals are $J_1=[4,11)$, $J_2=[6,10)$ and $J_3=[9,11)$. The order $e_1,e_2,e_3$ costs $263$ trilaterations, and the order $e_3,e_2,e_1$ costs $57$, since each edge covers part of the next one before that edge is processed.

The search tests $2^{|U|}$ assignments per edge, one for each combination of values of the exposed links. Previous studies \citep{souza2023ordered, souza2024branch} considered the number of assignments as a measure of computational effort. Under our indexing convention, the corresponding objective is $A(\pi)=\sum_{r=1}^m 2^{|U_r(\pi)|}$, which depends only on the number of exposed links in each interval. For $K=3$, the earlier formulations associate the edge $e_r=\{v_i,v_j\}$ with the index set $\{i+3,\ldots,j\}$, which contains one more element than $J_r$. For this reason, intervals that only touch in our model overlap in theirs, and the optimal orders of the two objectives may differ. \citet{souza2023ordered} also assign zero cost to the edges with an empty exposed part.

\section{HIOP and nested superadditivity}\label{sec:hio}

The cost model derived in Section~\ref{sec:sbbu} suggests a generalization of the IOP in which each interval has its own cost function defined on subsets of the interval. We formalize this generalization as the HIOP and identify a condition under which nested intervals can be processed in order of inclusion without increasing the total cost.

\subsection{Intervals, orders and costs}\label{sec:hio-definicao}

Consider a finite family $\mathcal J=\{J_1,\ldots,J_m\}$ of pairwise distinct integer intervals. We write $J_r=[a_r,b_r)=\{a_r,\ldots,b_r-1\}$, with integers $a_r<b_r$. An order $\pi$ processes the intervals one at a time, and we write $J_s\prec_\pi J_r$, or $s\prec_\pi r$, when $J_s$ is processed before $J_r$.

When an interval $J_r$ is processed, some of its elements may already be covered by preceding intervals. The remaining elements form the exposed part $U_r(\pi)$ of $J_r$, defined by \eqref{eq:parte-exposta}. Each interval $J_r$ is associated with a cost function $f_r:2^{J_r}\to\mathbb R$, where $f_r(U)$ denotes the cost of processing $J_r$ with exposed part $U\subseteq J_r$. In particular, $f_r(\varnothing)$ is the cost of processing a fully covered interval.

\begin{definition}\label{def:hio}
	Given the family $\mathcal J$ and, for each $J_r$, a cost function $f_r:2^{J_r}\to\mathbb R$, the \emph{Heterogeneous Interval Ordering Problem} (HIOP) is to find an order $\pi$ of the intervals that minimizes the total cost
	\begin{equation}\label{eq:custo-hio}
		W(\pi)=\sum_{r=1}^m f_r\bigl(U_r(\pi)\bigr).
	\end{equation}
\end{definition}

Ordering the pruning edges is an instance of the HIOP. In it, the edges play the role of the intervals, the links play the role of the elements, and each edge $e_r$ has the cost $f_r$ of \eqref{eq:custo-prefixos}, so that \eqref{eq:custo-hio} coincides with \eqref{eq:custo-ordem}. The correspondence between pruning edges and their associated intervals is one-to-one, since the endpoints of $J_e=[i+K,j)$ uniquely determine the pair $(i,j)$. Since this cost depends on which links are exposed, the HIOP defines the costs on sets.

When the cost depends only on the cardinality of the exposed part, we keep the symbol $f_r$ for the function $f_r:\{0,\ldots,|J_r|\}\to\mathbb R$, evaluated at $x=|U_r(\pi)|$, with the convention $f_r(\varnothing)=f_r(0)$.

The classical IOP \citep{durr2012interval, pawlowski2026computational} considers real intervals and a common cost function of the length of the exposed part. The following lemma shows how to represent this formulation within the HIOP by assigning an appropriate length to each elementary segment determined by the interval endpoints.

\begin{lemma}[Real intervals]\label{lem:intervalos-reais}
	Let $[a_1,b_1),\ldots,[a_m,b_m)$ be pairwise distinct nonempty real intervals, and let $f:[0,\infty)\to\mathbb R$ be a common cost function of the exposed length. There is an HIOP instance with $m$ integer intervals in which every order has the same cost as in the real instance.
\end{lemma}

\begin{proof}
	Let $z_1<\cdots<z_k$ be the distinct endpoints of the $m$ intervals, where $k\le 2m$. We call the intervals $I_i=[z_i,z_{i+1})$ the \emph{elementary segments} and denote their lengths by $\ell_i=z_{i+1}-z_i$. Each real interval $[a_r,b_r)=[z_{i_r},z_{j_r})$ is the union of the consecutive segments $I_{i_r},\ldots,I_{j_r-1}$ and is represented in the HIOP by the integer interval $J_r=[i_r,j_r)$. Since all interval endpoints belong to $\{z_1,\ldots,z_k\}$, each elementary segment is either entirely covered or entirely uncovered at every stage of the ordering process. The exposed part of the real interval then corresponds to the set $U\subseteq J_r$ of the indices of its segments not yet covered, and has total length $\sum_{i\in U}\ell_i$. A function $f$ of the length therefore induces the set function $f_r(U)=f\bigl(\sum_{i\in U}\ell_i\bigr)$. In each order, $f_r$ applied to the exposed part of $J_r$ gives the same value as $f$ applied to the length of the exposed part of the real interval, and so every order has the same cost in both instances.
\end{proof}

\subsection{Nested superadditivity}\label{sec:superaditividade}

In Figure~\ref{fig:ordem}, the order $e_3,e_2,e_1$ checks the edges $e_3$ and $e_2$, whose intervals are contained in $J_1$, before $e_1$, and costs $57$ trilaterations, compared with $263$ for the reverse order. This preference for processing the intervals contained in others first already appears in the homogeneous case.

A fully covered interval incurs a cost of $f(0)$. The additional cost associated with an exposed length $x$ is therefore $f(x)-f(0)$, and we denote the corresponding function by $f-f(0)$. This function is \emph{superadditive} if $f(x+y)+f(0)\ge f(x)+f(y)$ for all nonnegative $x$ and $y$ such that $x$, $y$ and $x+y$ belong to its domain. In other words, the additional cost of exposing a length $x+y$ in one interval is at least the sum of the additional costs of exposing lengths $x$ and $y$ separately. Under this condition, some optimal order processes each interval after the intervals properly contained in it \citep{pawlowski2026computational}.

The cost of the SBBU algorithm, however, is not homogeneous, and with heterogeneous costs this property depends on how the functions of two nested intervals compare. When one interval is properly contained in another ($J_r\subsetneq J_s$), we call $J_r$ a \emph{subinterval} and $J_s$ a \emph{superinterval}. Processing the subinterval first may reduce the exposed part of the superinterval. Nested superadditivity requires that, whenever the two intervals are processed consecutively, placing the subinterval first cannot increase their combined cost, regardless of the preceding intervals.

To make this requirement precise, consider a set $Q\subseteq\mathcal J\setminus\{J_r,J_s\}$ of intervals processed before $J_r$ and $J_s$. The part of the superinterval that remains exposed after $Q$ is $U=J_s\setminus\bigcup_{J_k\in Q}J_k$, and we say that $U$ is \emph{feasible} for the pair $(J_r,J_s)$ when it has this form for some $Q$. This part splits into $U\setminus J_r$, outside the subinterval, and $U\cap J_r$, inside it. If the superinterval comes first, it finds $U$, and the subinterval arrives fully covered, with joint cost $f_s(U)+f_r(\varnothing)$. If the subinterval comes first, it finds $U\cap J_r$ and leaves $U\setminus J_r$ to the superinterval, with joint cost $f_r(U\cap J_r)+f_s(U\setminus J_r)$.

\begin{definition}\label{def:superaditividade}
	A family $\{f_r\}$ satisfies \emph{nested superadditivity} when, for every nested pair $J_r\subsetneq J_s$ and every exposed part $U$ feasible for the pair $(J_r,J_s)$,
	\begin{equation}\label{eq:superaditividade-aninhada}
		f_s(U)+f_r(\varnothing)\ \ge\ f_r(U\cap J_r)+f_s(U\setminus J_r),
	\end{equation}
	and it satisfies the \emph{strong form} of nested superadditivity when \eqref{eq:superaditividade-aninhada} holds for every $U\subseteq J_s$.
\end{definition}

The inequality in the definition is required only for the feasible exposed parts. These parts depend on how the other intervals of the family overlap the pair, so the condition depends on the rest of the family. The strong form involves only $f_r$ and $f_s$ and has no such dependence. It implies the inequality in the definition, because every feasible exposed part is a subset of $J_s$.

When the functions depend only on the cardinality, we write $x=|U\setminus J_r|$ and $y=|U\cap J_r|$, and the strong form is equivalent to
\begin{equation}\label{eq:superaditividade-retangular}
	f_s(x+y)+f_r(0)\ge f_r(y)+f_s(x),
	\qquad
	x\in\{0,\ldots,|J_s|-|J_r|\},\ y\in\{0,\ldots,|J_r|\}.
\end{equation}

When all the functions coincide with a single $f$, the inequality takes the form
\begin{equation}\label{eq:superaditividade-homogenea}
	f(x+y)+f(0)\ \ge\ f(x)+f(y),
\end{equation}
which is the superadditivity of $f-f(0)$ used by \citet{durr2012interval} and \citet{pawlowski2026computational}. For a fixed instance, it is required only for the pairs $(x,y)$ within the bounds of \eqref{eq:superaditividade-retangular}, and it is therefore weaker than the superadditivity of $f-f(0)$ on all nonnegative integers.

For real intervals, the integer instance of Lemma~\ref{lem:intervalos-reais} inherits the condition. For a nested pair $J_r\subsetneq J_s$ and a set $U\subseteq J_s$, the disjoint parts $U\setminus J_r$ and $U\cap J_r$ have real lengths $x$ and $y$, and $x+y$ is the length of $U$. When $f-f(0)$ is superadditive on the nonnegative reals, we have
\begin{equation*}
	f_s(U)+f_r(\varnothing)=f(x+y)+f(0)\ge f(x)+f(y)=f_s(U\setminus J_r)+f_r(U\cap J_r),
\end{equation*}
which is the strong form of \eqref{eq:superaditividade-aninhada}. The homogeneous superadditive case solved in polynomial time by \citet{pawlowski2026computational} is therefore a special case of nested superadditivity. The cost of the SBBU algorithm, which motivated the condition, also satisfies it.

\begin{proposition}[Cost of the SBBU algorithm]\label{prp:sbbu-custo}
	The costs $f_r$ of \eqref{eq:custo-prefixos}, from the depth-first search of the SBBU algorithm, satisfy the strong form of nested superadditivity.
\end{proposition}

\begin{proof}
	Let $e_r$ and $e_s$ be pruning edges with $J_r=[a_r,b_r)\subsetneq J_s=[a_s,b_s)$, and let $U\subseteq J_s$. Write $Y=U\cap J_r$, $X=U\setminus J_r$ and $\alpha=|X\cap[a_s,a_r)|$. It suffices to show that $f_s(U)-f_s(X)\ge f_r(Y)-f_r(\varnothing)$, which is \eqref{eq:superaditividade-aninhada} rewritten. By \eqref{eq:custo-prefixos}, the difference $f_s(U)-f_s(X)$ is the sum, over the positions $p$ of $e_s$, of the terms $2^{|U\cap[a_s,p)|}-2^{|X\cap[a_s,p)|}$. Since $U$ and $X$ differ only in $Y\subseteq J_r$, we split the positions according to how the prefix $[a_s,p)$ meets $J_r$. Before the subinterval, with $p<a_r$, the prefix does not intersect $J_r$, and the term is zero. Inside it, with $a_r\le p\le b_r$, the prefix contains the $\alpha$ elements of $X$ and the elements of $Y$ in $[a_r,p)$, because $X$ has no elements in $J_r$. The term is then $2^{\alpha}\bigl(2^{|Y\cap[a_r,p)|}-1\bigr)$. After the subinterval, with $p>b_r$, the prefix contains all of $Y$, and the term is $2^{|X\cap[a_s,p)|}\bigl(2^{|Y|}-1\bigr)$. Finally, the positions of $e_r$ are exactly $a_r,\ldots,b_r$, and $f_r(\varnothing)$ counts one unit per position. Thus
	\begin{equation*}
		\begin{aligned}
			f_s(U)-f_s(X)&=\sum_{p=a_s}^{b_s}\Bigl(2^{|U\cap[a_s,p)|}-2^{|X\cap[a_s,p)|}\Bigr)\\
			&=\sum_{p=a_r}^{b_r}2^{\alpha}\bigl(2^{|Y\cap[a_r,p)|}-1\bigr)+\sum_{p=b_r+1}^{b_s}2^{|X\cap[a_s,p)|}\bigl(2^{|Y|}-1\bigr)\\
			&=2^{\alpha}\bigl(f_r(Y)-f_r(\varnothing)\bigr)+\sum_{p=b_r+1}^{b_s}2^{|X\cap[a_s,p)|}\bigl(2^{|Y|}-1\bigr).
		\end{aligned}
	\end{equation*}
	The last sum is nonnegative. Each term of $f_r(Y)$ is at least 1, so $f_r(Y)-f_r(\varnothing)\ge0$, and since $2^\alpha\ge1$, we obtain the desired inequality.
\end{proof}

The inequality compares the additional costs incurred by the exposed links in the two nested intervals. Computing the positions along the larger interval includes all computations required within the smaller one. Earlier exposed links may increase their multiplicity, while subsequent vertices contribute additional nonnegative terms.

The cost of the SBBU algorithm, however, lies outside the homogeneous case, even when the elements are given distinct lengths, as are the elementary segments of Lemma~\ref{lem:intervalos-reais}. Adding a constant to the function of an interval does not change the optimal orders, so it suffices to compare the increases $f_r(U)-f_r(\varnothing)$. Take $J_r=[2,3)\subsetneq J_s=[1,4)$, with the costs of \eqref{eq:custo-prefixos}, and the intervals $[1,2)$ and $[3,4)$. Link $2$ is exposed alone in $J_r$ when $J_r$ comes first, and in $J_s$ when $[1,2)$ and $[3,4)$ come before it. The homogeneous case would give both intervals the same increase $f(\ell_2)-f(0)$, where $\ell_2$ is the length of element $2$. In the depth-first search, however, the increases differ, with $f_r(\{2\})-f_r(\varnothing)=3-2=1$ and $f_s(\{2\})-f_s(\varnothing)=6-4=2$. No choice of $f$ and of the lengths therefore reproduces this cost.

\section{Dynamic programming}\label{sec:pd}

We extend the dynamic programming approach of \citet{pawlowski2026computational} to heterogeneous cost functions. The approach combines a recurrence over subproblems defined by integer intervals with a restriction on the exposed sets considered at each transition. We first derive the recurrence for arbitrary cost functions and establish the conditions under which restricting the candidate sets preserves optimality. Section~\ref{sec:tratabilidade} shows how to construct such a family of candidates under nested superadditivity.

To simplify the formulas of the recurrence, we assume $f_r(\varnothing)=0$ for every $r$. This assumption entails no loss of generality. Given arbitrary functions $f_r$, we define $\tilde f_r(U)=f_r(U)-f_r(\varnothing)$, so that $\tilde f_r(\varnothing)=0$, and we denote by $\tilde W$ the total cost \eqref{eq:custo-hio} computed with the functions $\tilde f_r$. For every order $\pi$,
\begin{equation}\label{eq:normalizacao}
	W(\pi)=\tilde W(\pi)+\sum_{r=1}^m f_r(\varnothing).
\end{equation}
The last term does not depend on $\pi$. Hence, the functions $\tilde f_r$ preserve the cost difference between any two orders and have the same optimal orders as the original ones. They also preserve nested superadditivity, since replacing $f_r$ and $f_s$ by $\tilde f_r$ and $\tilde f_s$ subtracts $f_r(\varnothing)+f_s(\varnothing)$ from both sides of \eqref{eq:superaditividade-aninhada}. It therefore suffices to solve the problem with the functions $\tilde f_r$ and to add $\sum_{r=1}^m f_r(\varnothing)$ to the optimal cost obtained.

\subsection{States and transitions}\label{sec:estados}

The decomposition underlying our recurrence follows from a simple observation about the last interval with a nonempty exposed part in a given order. Consider an interval $C$ that is the union of some intervals of $\mathcal J$ and fix an order of the intervals contained in $C$. Let $J_r$ be the last interval of this order that finds a nonempty exposed part $U$. The intervals before $J_r$ cover $C\setminus U$, and those after it arrive fully covered. For any set of integers, we call its maximal intervals its \emph{components}. Let $D_1,\ldots,D_p$ denote the components of $C\setminus U$. Since no interval before $J_r$ intersects $U$, each of them is contained in a single component, and each component is the union of the earlier intervals contained in it. The order may interleave intervals of distinct components, but they are disjoint and do not cover one another's elements. The exposed part of an earlier interval then depends only on the intervals of its component that precede it, and the cost of the intervals before $J_r$ is the sum of the costs obtained in each component.

Each component is, in turn, an interval formed by the union of intervals of $\mathcal J$, and the same reasoning applies to it. We call an interval $C=[a,b)$ a \emph{state} if it coincides with the union of some nonempty subfamily of $\mathcal J$. It represents the subproblem of ordering the subfamily $\mathcal J_C=\{J_r\in\mathcal J:J_r\subseteq C\}$, whose optimal cost is
\begin{equation}\label{eq:opt}
	\operatorname{OPT}(C)=\min_{\pi}\ \sum_{J_r\in\mathcal J_C} f_r\bigl(U_r(\pi)\bigr),
\end{equation}
where the minimum ranges over the orders $\pi$ of $\mathcal J_C$. We denote by $\mathcal C$ the collection of all states. We write $\mathcal E$ for the set of endpoints $a_r$ and $b_r$ of the intervals of $\mathcal J$, with $|\mathcal E|\le 2m$. A state is a union of intervals of $\mathcal J$, and its two endpoints are endpoints of intervals of this union. Hence, the endpoints of every state belong to $\mathcal E$, and $|\mathcal C|\le\binom{2m}{2}=O(m^2)$.

When the components $D_1,\ldots,D_p$ of a set $X$ of integers are all states, as happens with $X=C\setminus U$, the intervals of $\mathcal J$ contained in $X$ are distributed among the components, and the least cost of ordering them is the sum of the optimal costs of the components. We then extend the notation to these sets, with $\operatorname{OPT}(\varnothing)=0$ and
\begin{equation}\label{eq:opt-componentes}
	\operatorname{OPT}(X)=\sum_{\ell=1}^p\operatorname{OPT}(D_\ell).
\end{equation}

We call $(r,U)$ an \emph{admissible transition} of a state $C$ if $\varnothing\neq U\subseteq J_r\subseteq C$ and every component of $C\setminus U$ is itself a state. These conditions ensure that the intervals contained in $C\setminus U$ can cover that set completely before $J_r$ is processed. Indeed, every pair that satisfies these conditions comes from some order of $\mathcal J_C$. The order that first processes the intervals contained in each component, then $J_r$, and finally the remaining intervals of $\mathcal J_C$ has $J_r$ as the last interval with a nonempty exposed part, and this part is $U$. The admissible transitions of $C$ are therefore exactly the pairs $(r,U)$ that some order of $\mathcal J_C$ produces. Hence, $\operatorname{OPT}(C)$ is the least value of $f_r(U)+\operatorname{OPT}(C\setminus U)$ over the admissible transitions $(r,U)$ of $C$, with $\operatorname{OPT}(C\setminus U)$ given by \eqref{eq:opt-componentes}.

\subsection{Sufficient candidates}\label{sec:teorema-geral}

An interval $J_r$ has $2^{|J_r|}-1$ nonempty subsets $U$. Examining all admissible transitions $(r,U)$ of a state $C$ could therefore require testing an exponential number of subsets $U$. To avoid this exhaustive search, we restrict the subsets tested in the recurrence to a family $\mathcal V$ of nonempty sets of integers, candidates for exposed parts, which we call a \emph{candidate family}. This restriction preserves the optimal value of every subproblem provided that, for each state $C\in\mathcal C$, there is at least one optimal order of $\mathcal J_C$ whose nonempty exposed parts all belong to $\mathcal V$. We say that a candidate family with this property is \emph{sufficient}.

\begin{theorem}[Recurrence with sufficient candidates]\label{thm:geral}
	If $\mathcal V$ is sufficient, then every state $C\in\mathcal C$ satisfies
	\begin{equation}\label{eq:recorrencia}
		\operatorname{OPT}(C)
		=
		\min_{\substack{U\in\mathcal V\\(r,U)\ \text{admissible}}}
		\bigl\{\operatorname{OPT}(C\setminus U)+f_r(U)\bigr\}.
	\end{equation}
\end{theorem}

\begin{proof}
	We extend the technique of \citet{pawlowski2026computational} to heterogeneous costs. We show that every admissible transition $(r,U)$ of $C$ satisfies
	\begin{equation*}
		\operatorname{OPT}(C)\le\operatorname{OPT}(C\setminus U)+f_r(U)
	\end{equation*}
	and that some admissible transition with $U\in\mathcal V$ satisfies the opposite inequality. Together, the two inequalities give \eqref{eq:recorrencia}.
	
	\emph{Upper bound.} Let $(r,U)$ be an admissible transition of $C$ and let $D_1,\ldots,D_p$ be the components of $C\setminus U$. Since $(r,U)$ is admissible, each $D_\ell$ belongs to $\mathcal C$ and coincides with the union of the intervals of $\mathcal J_{D_\ell}$. For each $\ell\in\{1,\ldots,p\}$, choose an optimal order $\pi_\ell$ of the subfamily $\mathcal J_{D_\ell}$, with cost $\operatorname{OPT}(D_\ell)$. We build an order of $\mathcal J_C$ by concatenating $\pi_1,\ldots,\pi_p$, followed by $J_r$ and, finally, by the remaining intervals of $\mathcal J_C$ in any order. Since the components $D_1,\ldots,D_p$ are pairwise disjoint, the intervals of a subfamily $\mathcal J_{D_\ell}$ do not intersect those of the others, and each interval of $\pi_\ell$ has the same exposed part in the concatenation as in $\pi_\ell$. Thus, the intervals of $\pi_1,\ldots,\pi_p$ together cost $\operatorname{OPT}(C\setminus U)$, by \eqref{eq:opt-componentes}, and cover $C\setminus U$. Next, since $U\subseteq J_r\subseteq C$, the exposed part found by $J_r$ is $J_r\setminus(C\setminus U)=U$, and $J_r$ costs $f_r(U)$. After $J_r$, the covered region is $(C\setminus U)\cup J_r=C$, so all subsequent intervals arrive with an empty exposed part and cost $f_k(\varnothing)=0$. The total cost of the constructed order is $\operatorname{OPT}(C\setminus U)+f_r(U)$. Since $\operatorname{OPT}(C)$ is the least cost among the orders of $\mathcal J_C$, the inequality follows.
	
	\emph{Lower bound.} Take an optimal order $\pi$ of $\mathcal J_C$ whose nonempty exposed parts lie in $\mathcal V$, which exists by hypothesis. Let $J_r$ be the last interval of $\pi$ with a nonempty exposed part and let $U$ be this part, so that $U\in\mathcal V$. The intervals after $J_r$ have empty exposed parts, and so $J_r$ and its predecessors cover $C$. Let $P$ be the union of the predecessors. Since $U$ is exposed, $P$ does not intersect $U$. Since $J_r\cup P=C$ and $J_r\setminus U\subseteq P$, we have $P=C\setminus U$. Each predecessor is contained in a single component of $C\setminus U$, and each component is the union of the predecessors contained in it and belongs to $\mathcal C$. Since, moreover, $U\subseteq J_r\subseteq C$, the pair $(r,U)$ is admissible.
	
	Restrict $\pi$ to the intervals contained in $C\setminus U$. The predecessors of $J_r$ keep their predecessors and their exposed parts. The other intervals contained in $C\setminus U$ come after $J_r$ and still have empty exposed parts, since the predecessors cover $C\setminus U$. The intervals of $\mathcal J_C$ that are not contained in $C\setminus U$ and come after $J_r$ cost zero. The cost of $\pi$ is then that of the restriction plus $f_r(U)$. The restriction induces, in each component of $C\setminus U$, an order of the intervals contained in it. The cost of the restriction is the sum of the costs of these induced orders and is therefore at least $\operatorname{OPT}(C\setminus U)$. Hence, $\operatorname{OPT}(C)\ge\operatorname{OPT}(C\setminus U)+f_r(U)$, which is at least the minimum in \eqref{eq:recorrencia}.
\end{proof}

\subsection{Evaluating the recurrence}\label{sec:calculo}

For each state $C=[a,b)$ and candidate $U\in\mathcal V$, the recurrence \eqref{eq:recorrencia} requires two quantities. The first is the cost $\operatorname{OPT}(C\setminus U)$, together with the check that all components of $C\setminus U$ are states. The second is the least cost $f_r(U)$ among the intervals $J_r$ with $U\subseteq J_r\subseteq C$. Computed directly, each of them takes $O(m)$ operations per pair $(C,U)$. The first goes through the components of $C\setminus U$ and tests each one for membership in $\mathcal C$. There are at most $m$ components for an exposed part, since each component lying between two elements of $U$ contains an interval processed earlier. The second goes through the $m$ intervals and tests $U\subseteq J_r\subseteq C$ in constant time for each one. With $O(m^2)$ states and a family of $O(m^2)$ candidates, such as the one in Section~\ref{sec:tratabilidade}, this would give $O(m^5)$ operations assuming constant-time cost evaluations, which is the time obtained by \citet{pawlowski2026computational} in the homogeneous superadditive case. Much of this work is repeated across states and candidates, and this subsection shows how to avoid this repetition. Lemma~\ref{lem:recorrencia-candidatos} isolates the part of $C\setminus U$ that does not depend on the state, so that it can be computed only once per candidate. Lemma~\ref{lem:recorrencia-minimos} avoids going through the $m$ intervals. The least cost $f_r(U)$ in $[a,b)$ is obtained in $O(1)$ operations from the values at two neighboring pairs and from the interval equal to $[a,b)$, when it exists.

To compute the two quantities with less work, we describe $U$ by its endpoints. Let $a_U=\min U$ and $b_U=\max U+1$. The interval $[a_U,b_U)$ is the smallest interval of integers that contains $U$, and we call it the \emph{interval hull} of $U$. The components of $[a_U,b_U)\setminus U$ are the \emph{internal gaps} of $U$. To handle at once the sets whose components are not all states, we extend the notation with $\operatorname{OPT}(X)=+\infty$ when some component of $X$ does not belong to $\mathcal C$. We write $S(U)=\operatorname{OPT}([a_U,b_U)\setminus U)$ for the sum of the optimal values of the internal gaps of $U$, which equals $+\infty$ when one of them is not a state. The condition $U\subseteq J_r\subseteq C$ of the second quantity can also be written in terms of the endpoints. Since $J_r=[a_r,b_r)$ is an interval, it contains $U$ if and only if $a_r\le a_U$ and $b_U\le b_r$. Thus, for any endpoints $a,b\in\mathcal E$, the condition $U\subseteq J_r\subseteq [a,b)$ is equivalent to $a\le a_r\le a_U$ and $b_U\le b_r\le b$, and the least cost of $U$ among these intervals is
\begin{equation}\label{eq:custo-minimo}
	M_U(a,b)=\min_{U\subseteq J_r\subseteq [a,b)} f_r(U)=\min_{r}\bigl\{f_r(U):\ a\le a_r\le a_U,\ b_U\le b_r\le b\bigr\},
\end{equation}
with $M_U(a,b)=+\infty$ when no interval satisfies these conditions, which includes the case $a\ge b$.

\begin{lemma}[Recurrence over candidates]\label{lem:recorrencia-candidatos}
	If $\mathcal V$ is sufficient, then every state $C=[a,b)\in\mathcal C$ satisfies
	\begin{equation}\label{eq:recorrencia-rapida}
		\operatorname{OPT}(C)=\min_{\substack{U\in\mathcal V\\ [a_U,b_U)\subseteq C}}\Bigl\{\operatorname{OPT}([a,a_U))+S(U)+\operatorname{OPT}([b_U,b))+M_U(a,b)\Bigr\}.
	\end{equation}
\end{lemma}

\begin{proof}
	Let $U\in\mathcal V$ satisfy $[a_U,b_U)\subseteq C$. Since the extreme elements $a_U$ and $b_U-1$ belong to $U$, they split $C\setminus U$ into the left segment $[a,a_U)$, the internal gaps $[a_U,b_U)\setminus U$, and the right segment $[b_U,b)$. The components of $C\setminus U$ are therefore the components of these three parts, and the extension of $\operatorname{OPT}$ gives
	\begin{equation*}
		\operatorname{OPT}(C\setminus U)=\operatorname{OPT}([a,a_U))+S(U)+\operatorname{OPT}([b_U,b)).
	\end{equation*}
	In the recurrence \eqref{eq:recorrencia}, a pair $(r,U)$ is admissible exactly when $U\subseteq J_r\subseteq C$, which implies $[a_U,b_U)\subseteq C$, and when all components of $C\setminus U$ belong to $\mathcal C$, that is, $\operatorname{OPT}(C\setminus U)<+\infty$. For a fixed $U$, $\operatorname{OPT}(C\setminus U)$ does not depend on $r$, and the minimum of $f_r(U)$ over the intervals $J_r$ with $U\subseteq J_r\subseteq C$ is $M_U(a,b)$. Substituting these two relations into \eqref{eq:recorrencia}, we obtain \eqref{eq:recorrencia-rapida}.
\end{proof}

Lemma~\ref{lem:recorrencia-candidatos} reduces the computation of $\operatorname{OPT}(C\setminus U)$ to the sum of three terms. Since the internal gaps of $U$ do not depend on the state $C$, the term $S(U)$ is computed only once per candidate and reused for all states. A candidate with some internal gap outside $\mathcal C$ has $S(U)=+\infty$ and can be discarded in advance.

To compute $M_U(a,b)$ without scanning all $m$ intervals again, we reuse the minima already computed for smaller intervals. The key observation is that every interval $J_r=[a_r,b_r)$ contained in $[a,b)$ either starts after $a$, ends before $b$, or coincides with $[a,b)$. Let $a^+$ be the smallest element of $\mathcal E$ greater than $a$, and let $b^-$ be the largest element of $\mathcal E$ less than $b$. Since $a_r$ and $b_r$ belong to $\mathcal E$, an interval that starts after $a$ is contained in $[a^+,b)$, and one that ends before $b$ is contained in $[a,b^-)$. These two cases are already covered by $M_U(a^+,b)$ and $M_U(a,b^-)$. The third case is covered by $g_U(a,b)$, which equals $f_r(U)$ when the interval $J_r=[a,b)$ exists and contains $U$, and $+\infty$ otherwise.

\begin{lemma}[Recurrence for the minima]\label{lem:recorrencia-minimos}
	Let $U$ be a candidate and let $a,b\in\mathcal E$. Then
	\begin{equation}\label{eq:recorrencia-minimos}
		M_U(a,b)=\min\bigl\{M_U(a^+,b),\ M_U(a,b^-),\ g_U(a,b)\bigr\},
	\end{equation}
	with $M_U(a^+,b)=+\infty$ when $a$ is the largest element of $\mathcal E$ and $M_U(a,b^-)=+\infty$ when $b$ is the smallest.
\end{lemma}

\begin{proof}
	Each term on the right is $+\infty$ or equals $f_r(U)$ for some interval $J_r$ that satisfies $a\le a_r\le a_U$ and $b_U\le b_r\le b$. Therefore, the right-hand side is at least $M_U(a,b)$. Conversely, let $J_r$ be an interval that satisfies these conditions. If $a_r>a$, then $a_r\ge a^+$, since $a_r\in\mathcal E$, and $f_r(U)$ appears in the minimum $M_U(a^+,b)$. If $b_r<b$, then $b_r\le b^-$, and $f_r(U)$ appears in the minimum $M_U(a,b^-)$. In the remaining cases, $J_r=[a,b)$ contains $U$, and $f_r(U)=g_U(a,b)$. Thus, the right-hand side is at most $M_U(a,b)$.
\end{proof}

\subsection{Algorithm and complexity}\label{sec:algoritmo}

This subsection fixes the order in which the recurrences \eqref{eq:recorrencia-rapida} and \eqref{eq:recorrencia-minimos} are evaluated and shows how to reconstruct an optimal order. These steps form Algorithm~\ref{alg:hio-dp}, which computes the optimal cost and an optimal order of the HIOP, and Theorem~\ref{thm:complexidade} counts its operations. The two recurrences are evaluated in a single sweep over the pairs of endpoints $a,b\in\mathcal E$ with $a<b$. We run through the left endpoints $a$ in decreasing order and, for each fixed $a$, through the right endpoints $b$ in increasing order. Since \eqref{eq:recorrencia-minimos} consults pairs $[a^+,b)$ and $[a,b^-)$ that may not belong to $\mathcal C$, the sweep goes through all pairs $a<b$ of $\mathcal E$, and not only those that are states. At each pair $(a,b)$, we first update $M_U(a,b)$ for every candidate $U\in\mathcal V$ by \eqref{eq:recorrencia-minimos} and, when $[a,b)$ is a state, we then compute $\operatorname{OPT}([a,b))$ by \eqref{eq:recorrencia-rapida}.

This traversal ensures that all required values are available when processing $(a,b)$. In \eqref{eq:recorrencia-minimos}, the entries $M_U(a^+,b)$ and $M_U(a,b^-)$ have already been computed in earlier iterations whenever $a^+<b$ and $a<b^-$. If $a$ and $b$ are consecutive endpoints, both entries equal $+\infty$ by convention. In \eqref{eq:recorrencia-rapida}, the state $[a,a_U)$, when nonempty, has the same left endpoint $a$ and right endpoint $a_U<b$, and was therefore computed earlier in the current loop over $b$. The state $[b_U,b)$ and the internal gaps of $U$ have a left endpoint greater than $a$ and were computed in earlier iterations of the loop over $a$.

The sweep yields only the optimal cost. To also obtain an optimal order, we record at each state $C$ a pair $(r^*(C),U^*(C))$ that attains the minimum in \eqref{eq:recorrencia}. From these records, the function Order of Algorithm~\ref{alg:hio-dp} reconstructs an optimal order recursively, repeating the construction of the upper bound in the proof of Theorem~\ref{thm:geral}. When the union of all intervals of $\mathcal J$ is not connected, its components $R_1,\ldots,R_q$ are disjoint states in $\mathcal C$. The optimal cost of the HIOP is then the sum $\sum_{j=1}^q\operatorname{OPT}(R_j)$, and the concatenation of the optimal orders reconstructed for $R_1,\ldots,R_q$ is an optimal order of $\mathcal J$.

The preprocessing of Algorithm~\ref{alg:hio-dp} builds the states and the internal gaps of the candidates and indexes the intervals of $\mathcal J$ by their endpoints, so that the interval equal to $[a,b)$, when it exists, is looked up directly in the computation of $g_U(a,b)$. Along with each $M_U(a,b)$, we store an index $r$ that attains this minimum, inherited from the term that attains the minimum in \eqref{eq:recorrencia-minimos}.

\begin{algorithm}[!htbp]
	\caption{\label{alg:hio-dp}Dynamic programming for the HIOP with candidates $\mathcal V$}
	\begin{algorithmic}[1]
		\Require Intervals $\mathcal J=\{J_1,\ldots,J_m\}$, functions $f_1,\ldots,f_m$ with $f_r(\varnothing)=0$, and a sufficient family $\mathcal V$
		\Ensure Optimal cost and an optimal order of the HIOP
		\State Build the collection of states $\mathcal C$
		\State For each $U\in\mathcal V$, build the list of internal gaps of $U$
		\State For each pair of endpoints of $\mathcal E$, record the interval of $\mathcal J$ with these endpoints, if it exists
		\For{each $a\in\mathcal E$, in decreasing order}
		\For{each $b\in\mathcal E$ with $b>a$, in increasing order}
		\State Compute $M_U(a,b)$ by \eqref{eq:recorrencia-minimos} for each $U\in\mathcal V$
		\If{$C=[a,b)\in\mathcal C$}
		\State Compute $\operatorname{OPT}(C)$ by \eqref{eq:recorrencia-rapida} and record $(r^*(C),U^*(C))$
		\EndIf
		\EndFor
		\EndFor
		\State $(R_1,\ldots,R_q)\gets$ components of the union of $\mathcal J$
		\State \Return $\sum_{j}\operatorname{OPT}(R_j)$ and \Call{Order}{$R_1$}, $\ldots$, \Call{Order}{$R_q$}
		\Function{Order}{$C$}
		\State $(D_1,\ldots,D_p)\gets$ components of $C\setminus U^*(C)$
		\State \Return \Call{Order}{$D_1$}, $\ldots$, \Call{Order}{$D_p$}, $J_{r^*(C)}$, and the remaining intervals of $\mathcal J_C$
		\EndFunction
	\end{algorithmic}
\end{algorithm}

\begin{theorem}[Complexity]\label{thm:complexidade}
	Let $\mathcal V$ be a sufficient candidate family, with each candidate given by the sorted list of its components. Algorithm~\ref{alg:hio-dp} computes the optimal cost and an optimal order of the HIOP using $O(m^2(m+|\mathcal V|))$ elementary operations and $O(m|\mathcal V|)$ evaluations of the functions $f_r$.
\end{theorem}

\begin{proof}
	Correctness follows from Lemmas \ref{lem:recorrencia-candidatos} and \ref{lem:recorrencia-minimos} and from the sweep order described above.
	
	We first sort the intervals of $\mathcal J$ by their left endpoints. For each of the $O(m^2)$ intervals $[a,b)$ with endpoints in $\mathcal E$, a linear scan determines whether the intervals of $\mathcal J$ contained in $[a,b)$ cover it completely. Constructing $\mathcal C$ therefore requires $O(m^3)$ operations. We use two tables indexed by $\mathcal E\times\mathcal E$, of size $O(m^2)$. The first stores $\operatorname{OPT}([x,y))$, with zero on the diagonal and $+\infty$ for nonempty intervals that are not states, and allows us to read in $O(1)$ operations whether $[x,y)$ is a state and what its optimal value is. The second stores, at each pair $(a,b)$, the index of the interval $J_r=[a,b)$, when it exists, and is filled in $O(m^2)$ operations. Every nonempty exposed part $U$ of an interval $J_r$ has endpoints $a_U,b_U\in\mathcal E$ and at most $m$ components. Indeed, $a_U$ is $a_r$ or the right endpoint of an earlier interval, and $b_U$ is $b_r$ or the left endpoint of an earlier interval. Each internal gap of $U$ contains some earlier interval, and so there are at most $m-1$ gaps. We discard the candidates without these properties, which are not exposed parts, and those with some internal gap outside $\mathcal C$. The family remains sufficient, and the test reads at most $m+1$ components of each candidate. For each remaining candidate, the interval hull $[a_U,b_U)$ and the $O(m)$ internal gaps are obtained in $O(m)$ operations, which adds up to $O(m|\mathcal V|)$ for the family. Since $J_r$ is an interval, testing $U\subseteq J_r$ amounts to checking $a_r\le a_U$ and $b_U\le b_r$ in $O(1)$ operations.
	
	In the sweep, the sum $S(U)$ of each candidate $U$ is computed the first time $U$ is consulted in \eqref{eq:recorrencia-rapida}. At that point, all internal gaps of $U$ already have their optimal values available, and the sum costs $O(m)$ operations. Over the whole run, these sums take $O(m|\mathcal V|)$ operations. By Lemma~\ref{lem:recorrencia-minimos}, each value $M_U(a,b)$ requires $O(1)$ elementary operations and at most one evaluation of $f_r$, performed only when an interval $J_r=[a,b)$ exists and contains $U$. For the $|\mathcal V|$ candidates and the $O(m^2)$ pairs of endpoints, this gives $O(m^2|\mathcal V|)$ operations. There are at most $m$ evaluations per candidate, hence $O(m|\mathcal V|)$ in total. With $S(U)$ and $M_U(a,b)$ available, it remains to evaluate $\operatorname{OPT}([a,a_U))$ and $\operatorname{OPT}([b_U,b))$. Since $a_U,b_U\in\mathcal E$, each of these terms is read from the table of $\operatorname{OPT}$ in $O(1)$ operations. Each pair of a state $C$ and a candidate $U$ thus costs $O(1)$ operations, and the $O(m^2)\cdot|\mathcal V|$ pairs add up to $O(m^2|\mathcal V|)$. Each recursive call selects one interval with a nonempty exposed part and partitions the remaining subproblem into disjoint components. There are at most $m$ such calls. A scan of the sorted endpoints identifies the components containing the first and last elements of each remaining interval, if any. Using this information, we can assign intervals to components in a single pass. The reconstruction thus takes $O(m)$ operations per call and $O(m^2)$ operations in total. Adding up the steps, the algorithm takes $O(m^3+m^2|\mathcal V|)=O(m^2(m+|\mathcal V|))$ operations and $O(m|\mathcal V|)$ evaluations.
\end{proof}

For each candidate $U$, it suffices to retain two rows of $M_U$ and the indices attaining the minima. To compute row $a$, the recurrence \eqref{eq:recorrencia-minimos} uses only the preceding row $a^+$ and entries already computed in row $a$. We store the winning interval and candidate separately for each state to reconstruct an optimal order after the sweep. Including the candidate descriptions and their internal gaps, the algorithm uses $O(m|\mathcal V|+m^2)$ storage locations.

\section{Polynomial-time solvability}\label{sec:tratabilidade}

Theorem~\ref{thm:complexidade} establishes the complexity of the DP algorithm in terms of the size of a sufficient candidate family. We now show that nested superadditivity (Section~\ref{sec:hio}) guarantees the existence of an optimal order whose structure restricts the possible exposed parts to $O(m^2)$ candidates. This family can be constructed in $O(m^3)$ operations, leading to an algorithm that requires $O(m^4)$ elementary operations and $O(m^3)$ cost evaluations. We then apply this result to the ordering of pruning edges in the SBBU algorithm.

Under nested superadditivity, processing the smaller interval first cannot increase the combined cost of two consecutive nested intervals. We show that this local property guarantees the existence of an optimal order that respects all inclusion relations.

\begin{definition}\label{def:compativel}
	An order $\pi$ of $\mathcal J$ is \emph{inclusion-compatible} when $J_r\subsetneq J_s$ implies $J_r\prec_\pi J_s$.
\end{definition}

\begin{lemma}[Eliminating inversions]\label{lem:troca-inversoes}
	Under nested superadditivity, for every order $\pi$ there is an inclusion-compatible order $\pi'$ whose cost is at most that of $\pi$. In particular, the HIOP admits an inclusion-compatible optimal order.
\end{lemma}

\begin{proof}
	A pair $(J_r,J_s)$ with $J_r\subsetneq J_s$ and $J_s\prec_\pi J_r$ is an \emph{inversion} of $\pi$. While inversions remain, we choose an interval $J_s$ that precedes one of its proper subintervals and choose, among the subintervals $J_r\subsetneq J_s$ that come after $J_s$, one that is inclusion-minimal. We move $J_r$ to the position immediately before $J_s$.
	
	Since $J_r\subseteq J_s$, all elements of $J_r$ were already covered by $J_s$ before the intervals placed between $J_s$ and $J_r$. Thus, only $J_r$ and $J_s$ can change their exposed parts. Let $U$ be the exposed part of $J_s$ before the move, which is feasible for the pair $(J_r,J_s)$. Before the move, $J_s$ found $U$ and $J_r$ was already fully covered, with joint cost $f_s(U)+f_r(\varnothing)$. After the move, $J_r$ finds $U\cap J_r$ and leaves $U\setminus J_r$ to $J_s$, with joint cost $f_r(U\cap J_r)+f_s(U\setminus J_r)$. By nested superadditivity \eqref{eq:superaditividade-aninhada}, the total cost of the order does not increase.
	
	Moving $J_r$ immediately before $J_s$ changes its relative order with $J_s$ and with the intervals that previously occurred between them. By the inclusion-minimality of $J_r$, none of the intervening intervals is properly contained in $J_r$. Hence, the move eliminates the inversion $(J_r,J_s)$ and creates no new inversions. Since there are at most $\binom{m}{2}$ inversions, a finite number of moves produces an inclusion-compatible order $\pi'$ with cost at most that of $\pi$.
\end{proof}

Without nested superadditivity, the conclusion of Lemma~\ref{lem:troca-inversoes} may fail, even when each $f_r-f_r(0)$ is superadditive. Consider $J_r=[1,2)\subsetneq J_s=[0,2)$, with $f_r(x)=100x$ and $f_s(x)=x$. Both functions are linear, but \eqref{eq:superaditividade-retangular} fails at $(x,y)=(1,1)$, since $f_s(2)+f_r(0)=2<101=f_r(1)+f_s(1)$. Because the superinterval $J_s$ charges less than the subinterval $J_r$ for the common element, the compatible order $(J_r,J_s)$ costs $101$, whereas the inverted order $(J_s,J_r)$ costs $2$.

By Lemma~\ref{lem:troca-inversoes}, it suffices to consider inclusion-compatible orders. In such orders, when $J_r$ is processed, all intervals properly contained in it have already appeared. The exposed part of $J_r$ is then determined by its first and last elements and by the intervals of $\mathcal J$ contained between them, and not by the rest of the order. This makes it possible to list all possible exposed parts without enumerating orders. For endpoints $a<b$ in $\mathcal E$, we define
\begin{equation*}
	U(a,b)=[a,b)\setminus\bigcup\,\{J_k\in\mathcal J:\ J_k\subsetneq[a,b)\}
\end{equation*}
and collect the nonempty sets $U(a,b)$ in the candidate family $\mathcal V$, which becomes the family used in Algorithm~\ref{alg:hio-dp}.

\begin{lemma}[Candidates from inclusion-compatible orders]\label{lem:candidatos-compativeis}
	The family $\mathcal V$ has $O(m^2)$ candidates and contains every nonempty exposed part of any inclusion-compatible order. It can be built in $O(m^3)$ operations, with each candidate represented by the sorted list of its components.
\end{lemma}

\begin{proof}
	There are at most $\binom{2m}{2}$ pairs $(a,b)$. With the intervals sorted by left endpoint, each $U(a,b)$ is obtained in $O(m)$ operations by removing from $[a,b)$ the union of the intervals properly contained in it, and this sweep produces the components of $U(a,b)$ in increasing order.
	
	Let $U\ne\varnothing$ be the exposed part of $J_r$ in an inclusion-compatible order, with first element $a$ and last element $b-1$. Since $J_r$ contains $a$ and $b-1$, it contains $[a,b)$. Every interval properly contained in $[a,b)$ is properly contained in $J_r$ and has already been processed. Conversely, any earlier interval that covers an element between $a$ and $b-1$ is properly contained in $[a,b)$, since it cannot cover the exposed elements $a$ and $b-1$. Hence, $U=U(a,b)$. Moreover, $a$ is the left endpoint of $J_r$ or the right endpoint of an earlier interval that covers $a-1$, and $b$ is the right endpoint of $J_r$ or the left endpoint of an earlier interval that covers $b$. Therefore, $a,b\in\mathcal E$ and $U\in\mathcal V$.
\end{proof}

The lemma concerns the whole family. Sufficiency requires, in each subfamily $\mathcal J_C$, an optimal order whose nonempty exposed parts lie in $\mathcal V$, and this remains to be checked.

\begin{theorem}[Polynomial algorithm under nested superadditivity]\label{thm:super}
	Under nested superadditivity, the family $\mathcal V$ is sufficient, and Algorithm~\ref{alg:hio-dp} solves the HIOP with $O(m^4)$ operations and $O(m^3)$ evaluations of the functions $f_r$, including the construction of $\mathcal V$.
\end{theorem}

\begin{proof}
	Let $C\in\mathcal C$. The condition holds in $\mathcal J_C$, since every feasible exposed part in $\mathcal J_C$ is also feasible in $\mathcal J$. By Lemma~\ref{lem:troca-inversoes}, $\mathcal J_C$ has an inclusion-compatible optimal order $\pi$. This order, followed by a compatible order of the intervals outside $\mathcal J_C$, is an inclusion-compatible order of $\mathcal J$, since an interval contained in some interval of $\mathcal J_C$ also belongs to $\mathcal J_C$. In this order, the intervals of $\mathcal J_C$ keep their exposed parts, which belong to $\mathcal V$ by Lemma~\ref{lem:candidatos-compativeis}. Hence, $\mathcal V$ is sufficient.
	
	By Lemma~\ref{lem:candidatos-compativeis}, the family $\mathcal V$ has $O(m^2)$ candidates and is built in $O(m^3)$ operations. With $|\mathcal V|=O(m^2)$ in Theorem~\ref{thm:complexidade}, the algorithm performs $O(m^4)$ operations and $O(m^3)$ evaluations.
\end{proof}

Lemma~\ref{lem:troca-inversoes} generalizes results of \citet{pawlowski2026computational} and \citet{durr2012interval} to heterogeneous costs on sets. \citet{pawlowski2026computational} build a candidate family that plays the same role, interval by interval. Defining $\mathcal V$ by the pairs of endpoints in $\mathcal E$ gives the same bounds with a shorter argument. Since $\mathcal V$ is defined only by the inclusions between the intervals, it may contain sets $U(a,b)$ that do not occur as an exposed part in any inclusion-compatible order. These extra candidates do not change the optimal value computed by \eqref{eq:recorrencia}. Theorem~\ref{thm:geral} requires only that the family contain the nonempty exposed parts of some optimal order of each subproblem, and every admissible transition corresponds to the cost of a valid order of $\mathcal J_C$.

Lemma~\ref{lem:troca-inversoes} requires nested superadditivity only on the feasible exposed parts, which depend on the other intervals of the family. For nondecreasing costs, the next proposition shows why we need the strong form to guarantee an inclusion-compatible optimal order independently of the other intervals. If a nested pair violates the strong form, we can extend it to a family in which every other nested pair satisfies the strong form, yet no optimal order respects all inclusions.

\begin{proposition}[Necessity of the strong form]\label{prp:necessidade}
	Let $J_r\subsetneq J_s$ be intervals endowed with cost functions $f_r:2^{J_r}\to\mathbb R$ and $f_s:2^{J_s}\to\mathbb R$ that are nondecreasing with respect to inclusion. The following statements are equivalent.
	\begin{enumerate}
		\item The pair $(J_r,J_s)$ satisfies the strong form of \eqref{eq:superaditividade-aninhada}.
		\item Every instance of the HIOP that contains $J_r$ and $J_s$, with the functions $f_r$ and $f_s$, admits an inclusion-compatible optimal order, provided that each additional interval has a cost function nondecreasing with respect to inclusion and every nested pair other than $(J_r,J_s)$ satisfies the strong form of \eqref{eq:superaditividade-aninhada}.
	\end{enumerate}
\end{proposition}

\begin{proof}
	If statement 1 holds, then all nested pairs of the instance satisfy the strong form of \eqref{eq:superaditividade-aninhada} and, in particular, the nested superadditivity of Definition~\ref{def:superaditividade}. Hence, Lemma~\ref{lem:troca-inversoes} guarantees an inclusion-compatible optimal order.
	
	For the converse, suppose that the strong form fails at some $U\subseteq J_s$, that is, $f_s(U)+f_r(\varnothing)<f_r(U\cap J_r)+f_s(U\setminus J_r)$. The inequality can fail only if $U\cap J_r\neq\varnothing$, since both sides coincide when $U\cap J_r=\varnothing$. Add to $J_r$ and $J_s$ the unit intervals $[x,x+1)$, for $x\in J_s\setminus U$, with identically zero cost functions. None of them coincides with $J_r$, and the only new nested pairs join a unit interval to $J_r$ or to $J_s$. For the pair $[x,x+1)\subsetneq J_s$, the strong form of \eqref{eq:superaditividade-aninhada} reduces to $f_s(V)\ge f_s(V\setminus\{x\})$ for every $V\subseteq J_s$, which holds because $f_s$ is nondecreasing, and the same holds for $J_r$. In any inclusion-compatible order, each unit interval precedes the intervals that contain it and costs zero. The subinterval $J_r$ then finds $J_r$ minus the unit intervals contained in it, which is $U\cap J_r$, and the superinterval $J_s$ finds $U\setminus J_r$. Every compatible order therefore costs $f_r(U\cap J_r)+f_s(U\setminus J_r)$. On the other hand, the order that first processes the unit intervals, then $J_s$, and finally $J_r$ costs $f_s(U)+f_r(\varnothing)$, which is strictly smaller. Hence, no optimal order of this instance is inclusion-compatible.
\end{proof}

Therefore, among the conditions that depend only on the functions of each nested pair, none weaker than the strong form of \eqref{eq:superaditividade-aninhada} guarantees the conclusion of Lemma~\ref{lem:troca-inversoes} in every instance with nondecreasing costs.

By Proposition~\ref{prp:sbbu-custo}, the costs $f_r$ of \eqref{eq:custo-prefixos} satisfy nested superadditivity, and Theorem~\ref{thm:super} applies to the ordering of the pruning edges in the SBBU algorithm.

\begin{corollary}[Optimal order of the pruning edges]\label{cor:sbbu}
	Algorithm~\ref{alg:hio-dp}, applied to the normalized cost functions $\tilde f_r(U)=f_r(U)-f_r(\varnothing)$ and the candidate family $\mathcal V$ of Lemma~\ref{lem:candidatos-compativeis}, computes an order of the pruning edges minimizing the total number $W$ of $K$-laterations defined in \eqref{eq:custo-ordem}. The algorithm requires $O(m^4)$ arithmetic operations, including cost evaluations, where $m=|E_P|$.
\end{corollary}

\begin{proof}
	Proposition~\ref{prp:sbbu-custo} and Theorem~\ref{thm:super} establish correctness. It remains to show that, after preprocessing each candidate $U$, the normalized cost associated with any interval containing $U$ can be evaluated with a constant number of arithmetic operations. For every nonempty $U$, we have
	\begin{gather*}
		f_r(U)-f_r(\varnothing)=Z(U)+\bigl(b_r-\max U\bigr)\bigl(2^{|U|}-1\bigr),
		\\
		Z(U)=\sum_{p=\min U}^{\max U}\Bigl(2^{|U\cap[\min U,p)|}-1\Bigr),
	\end{gather*}
	since each position $p>\max U$ contributes $2^{|U|}-1$ and the positions before $\min U$ contribute zero. The term $Z(U)$ does not depend on the edge. Within the interval hull of each candidate $U\in\mathcal V$, there are $O(m)$ alternating exposed and covered segments. Along a covered segment, the exponent remains constant, whereas along an exposed segment it increases by one at each step. The corresponding powers of two therefore form either a constant sequence or a geometric progression. Using their closed-form sums and subtracting one for each position, we compute $Z(U)$ in $O(m)$ arithmetic operations per candidate. Here we count a binary shift to form a power of two as one operation. Once $Z(U)$, $\max U$ and $2^{|U|}-1$ have been stored, each increment takes $O(1)$ arithmetic operations.
\end{proof}

Theorem~\ref{thm:super} counts operations on cost values, whose size is bounded in the DMDGP. An instance with $n$ vertices has $|J_r|+1\le n$ and $m\le n^2$, so the cost $W$ of any order has $O(n)$ bits. An optimal order of the pruning edges can therefore be computed in polynomial time even when bit operations are counted.

\section{NP-completeness}\label{sec:dificuldade}

In the homogeneous case, superadditivity of the additional cost $f-f(0)$ guarantees polynomial-time solvability \citep{pawlowski2026computational}. For heterogeneous costs, a natural question is whether the same property imposed separately on each cost function provides a similar guarantee. We show that the decision version of the HIOP is NP-complete even when all cost functions are positive rational multiples of the same convex and superadditive function.

In the decision version of the HIOP, an instance consists of the intervals, the cost functions and a threshold $L$, and the question is whether there is an order of cost at most $L$. The reduction uses instances of a restricted type, with costs of the form $f_r(x)=w_r\,x^2$, each given by its rational weight $w_r$, and with the interval endpoints given in binary. In the families used, any two intervals are either disjoint or one contains the other, and we call such families \emph{laminar}. Given an order, the exposed part of each interval is a union of at most $m$ segments whose endpoints are endpoints of intervals of the family. Its size is obtained with $O(m)$ operations on these endpoints, and the cost of the order is computed in time polynomial in the input size. The order therefore serves as a certificate, and the problem belongs to NP.

The reduction starts from the integer partition problem, PARTITION, which is NP-complete \citep{karp1972reducibility}. Given positive integers $x_1,\ldots,x_n$ with sum $S$, it asks whether some subset sums to $S/2$. Without loss of generality, we assume that $S$ is even and that $x_k\le S/2$ for every $k$, since otherwise no subset sums to $S/2$. These assumptions imply $n\ge2$. The proof of the next theorem transforms each such instance into an instance of the HIOP.

\begin{theorem}[Weighted costs]\label{thm:np-ponderado}
	The decision version of the HIOP with cost functions $f_r(x)=w_r x^2$ and positive rational weights is NP-complete, even for laminar families in which $w_r>w_s$ whenever $J_r\subsetneq J_s$.
\end{theorem}

\begin{proof}
	Given an instance of PARTITION, let $S_0=0$ and $S_k=x_1+\cdots+x_k$. The family consists of the intervals $J_k=[S_{k-1},S_k)$, for $k=1,\ldots,n$, and $J_0=[0,S)$. The intervals $J_1,\ldots,J_n$ are disjoint, have $|J_k|=x_k$ and cover $J_0$, so the intervals of the family are distinct when $n\ge2$. Take $w_k=1/x_k$, for $k\ge1$, and $w_0=1/S$, with threshold $L=3S/4$. Since $x_k\le S/2$, we have $w_k\ge2/S>w_0$, and the weights decrease along the only proper inclusions of the family, $J_k\subsetneq J_0$.
	
	In any order, each $J_k$ placed before $J_0$ finds its whole segment exposed and costs $w_k\,x_k^2=x_k$, and each $J_k$ placed after it is already fully covered and costs zero. Let $y$ be the sum of the $x_k$ of the intervals placed before $J_0$. The exposed part of $J_0$ has $S-y$ elements, and the cost of the order is $T(y)=y+(S-y)^2/S$. A direct computation gives $T(y)-L=(y-S/2)^2/S$. Hence, $T(y)\ge L$, with equality if and only if $y=S/2$. Since $y$ ranges over the subset sums of $\{x_1,\ldots,x_n\}$ as the order varies, there is an order of cost at most $L$ if and only if some subset sums to $S/2$. The constructed instance has $n+1$ intervals, and its endpoints, weights and threshold have size polynomial in the size of the PARTITION instance. Hence, the HIOP is NP-hard in this class and, since it belongs to NP, it is NP-complete.
\end{proof}

The HIOP instance built in the proof of Theorem~\ref{thm:np-ponderado} violates nested superadditivity because the weight of $J_0$ is smaller than the weights of the intervals it contains. When the small intervals other than $J_k$ come before $J_0$ and $J_k$, the exposed part $U=J_k$ is feasible for the pair $J_k\subsetneq J_0$. Since the costs of the empty set are zero, the left-hand side of \eqref{eq:superaditividade-aninhada} equals $f_0(J_k)=x_k^2/S$, which is smaller than the right-hand side, $f_k(J_k)=x_k$, because $x_k<S$. The superinterval thus covers the elements of $J_k$ at a lower cost than $J_k$ itself. With weights that do not decrease with inclusion, this does not happen. Consider cost functions $f_r=w_r\varphi$, where $\varphi$ is convex and nondecreasing, $\varphi(0)=0$, and the weights satisfy $0\leq w_r\leq w_s$ whenever $J_r\subsetneq J_s$. For integers $x,y\ge0$, convexity and monotonicity give
\begin{equation*}
	w_s\bigl(\varphi(x+y)-\varphi(x)\bigr)\ \ge\ w_s\,\varphi(y)\ \ge\ w_r\,\varphi(y),
\end{equation*}
which is the strong form \eqref{eq:superaditividade-retangular}. By Theorem~\ref{thm:super}, the resulting HIOP instance can be solved with $O(m^4)$ elementary operations and $O(m^3)$ cost evaluations. For weighted quadratic costs, the HIOP is polynomially solvable when $w_r\leq w_s$ whenever $J_r\subsetneq J_s$. Reversing this inequality strictly yields a class for which the decision problem is NP-complete, even when the intervals form a laminar family.

A laminar family of this kind appears in the reduction of \citet{durr2012interval}, in which a larger interval covers disjoint intervals placed side by side. There, a single function, zero at the powers of 2 and equal to the identity elsewhere, reaches the low cost only when the exposed part of the larger interval has length $2^N$, and an auxiliary interval adjusts this length. Here, the cost $T(y)$ in the proof of Theorem~\ref{thm:np-ponderado} attains its minimum exactly at the target $y=S/2$, with no auxiliary interval. The main difference lies in the functions. The cost function used by \citet{durr2012interval} is neither monotone nor superadditive. In particular, their construction lies outside the homogeneous superadditive case, for which ordering a laminar family by nondecreasing interval length yields an optimal solution \citep{durr2012interval}. In Theorem~\ref{thm:np-ponderado}, all cost functions share the same quadratic form. The reduction exploits the variation of the weights across nested intervals, showing that this restricted form of heterogeneity is sufficient to establish NP-hardness. For the same reason, the result does not follow from the reductions of \citet{pawlowski2026computational}, which use a single function without the superadditivity of $f-f(0)$. On the other hand, the reduction of \citet{durr2012interval} also proves that the problem admits no constant-factor approximation, a result that ours does not provide.

\section{Computational experiments}\label{sec:exemplos}

We evaluate the ordering strategies proposed in the literature on instances derived from protein structures, using the minimum number of trilaterations as the reference cost. The experiments ran on a server with a 64-core AMD EPYC 9554 processor, 384 GB of RAM and Debian 13. The DP algorithm was implemented in C++ and compares costs using exact integer arithmetic.

We selected 500 protein chains containing between 101 and 150 residues from NMR structures deposited in the Protein Data Bank (PDB) \citep{berman2000protein}. To reduce sequence redundancy, we required that no two chains share more than 20\% sequence identity over at least 80\% of the shorter sequence \citep{fu2012cdhit, li2006cdhit}. The vertices $v_1,\ldots,v_n$ are the backbone atoms N, C$_\alpha$ and C, numbered in chain order, and $n$ ranges from 303 to 450. Each vertex is joined by discretization edges to the three preceding vertices. There is a pruning edge $\{v_i,v_j\}$ between any two atoms of type N or C whose distance is less than a cutoff, provided that $|j-i|>3$.

We computed the distances directly from the atomic coordinates of the deposited structures, ensuring feasibility by construction. The resulting instances are intended to reflect selected geometric features of NMR-derived distance constraints. In particular, the 5~Å cutoff was motivated by the range of proton--proton distance information commonly obtained from nuclear Overhauser effect measurements \citep{wuthrich1989protein}. The torsion angles that involve hydrogens around the backbone bonds can be written as functions of the angles $\phi$ and $\psi$ \citep{darocha2023pseudo}, whose end atoms are C and N. For this reason, we restrict the pruning edges to pairs of N and C atoms.

Since NMR data usually provide far fewer distances, we remove a fraction of the pruning edges at four levels, 0, 25, 50 and 75\%. To do so, we draw the edges to be kept without replacement, each with probability proportional to $d_e^{-6}$, where $d_e$ is its distance. This weighting scheme is motivated by the inverse sixth-power dependence of nuclear Overhauser effects on interproton distances \citep{wuthrich1989protein}. Consequently, edges corresponding to larger spatial distances are less likely to be retained. For each chain, the edges kept at a level are among those kept at the previous level. The 2,000 instances have 51 to 910 pruning edges, and the median of the optimal $W$ rises from $1.7\times10^5$ trilaterations at the 0\% level to $1.5\times10^{11}$ at the 75\% level.

Let $\pi_W$ be an order that minimizes $W$, computed by the DP algorithm described in Corollary~\ref{cor:sbbu}. Running as a single process pinned to one CPU core, the DP algorithm required at most 0.18 s per instance, with a maximum memory usage of 43.3 MB. As the criterion for comparing the orders, we use the \emph{percentage deviation}
\begin{equation}\label{eq:desvio}
	\rho_W(\pi)=100\left(\frac{W(\pi)}{W(\pi_W)}-1\right).
\end{equation}

We compare four strategies for ordering the pruning edges.

\begin{enumerate}
	\item \textbf{Natural ordering (NO)} \citep{goncalves2021new}. The pruning edges $\{v_i,v_j\}$, with $i<j$, are sorted by increasing $j$, with ties broken by decreasing $i$. This is the original order of the SBBU algorithm, mentioned in the introduction.
	\item \textbf{Greedy heuristic (GH)} \citep{souza2023ordered}. At each step, the heuristic selects an edge with the smallest number of free links. Ties are broken according to the natural ordering, first by increasing $j$ and then by decreasing $i$.
	\item \textbf{\emph{Branch-and-bound} (BB)} \citep{souza2024branch}. Starting from the greedy solution, the algorithm searches for an order that minimizes $A$ as defined in Section~\ref{sec:busca}. Among orders with the same value of $A$, BB favors the one with the smaller number of trilaterations computed without reusing positions, given by $\sum_{r=1}^m (|J_r|+1)2^{|U_r(\pi)|}$. We impose a time limit of 60 seconds per instance and retain the best order found.
	\item \textbf{Optimal assignment count ($\pi_A$).} Among all orders minimizing $A$, we select one that minimizes $W$. We compute $\pi_A$ using the same DP algorithm, with costs given by pairs $\bigl(2^{|U|},f_r(U)\bigr)$ compared lexicographically, where $U\subseteq J_r$ is the exposed part. These pairs satisfy nested superadditivity, because the additional cost $2^k-1$ for $k$ free links is superadditive and, when the first coordinates tie, Proposition~\ref{prp:sbbu-custo} applies.
\end{enumerate}

Table~\ref{tbl:metodos} reports two measures for each removal level. The \emph{mean excess factor} is the geometric mean of the ratios $W(\pi)/W(\pi_W)$ over the 500 instances. We also report the number of instances for which the cost exceeds the optimum by more than 10\%. NO costs, on average, 13 to 62 times the optimum and deviates by more than 10\% in more than half of the instances at each level. GH and BB cost 3\% to 12\% more on average, but deviate by more than 10\% in up to 67 of the 500 instances and reach 2,552\%, that is, more than 26 times the optimum, on instance \texttt{5LSD} at the 50\% level. Within the 60-second time limit, BB provided only marginal improvements over GH in terms of $W$. It attained the optimal value of $A$ in 1,298 of the 2,000 instances, although it certified optimality in only one instance.

The order $\pi_A$, which minimizes $A$ and breaks ties by $W$, attained the optimal value of $W$ in 1,202 of the 2,000 instances, so that 60.1\% of the instances admitted an order minimizing both objectives. Across the four removal levels, the mean excess factor ranged from 1.01 to 1.03. Nevertheless, the deviation exceeded 10\% in 81 instances and reached a maximum of 2,552\%. Thus, even the best order among those minimizing $A$ can require substantially more trilaterations than an order minimizing $W$.

\begin{table}[!htp]
	\centering
	\caption{Deviation of the orders from $\pi_W$ on the 500 instances at each removal level. The mean excess factor is the geometric mean of $W(\pi)/W(\pi_W)$, and the cases above 10\% are the instances with $\rho_W>10\%$.}\label{tbl:metodos}
	\begin{tabular}{@{}ccrrrr@{}}
		\toprule
		Measure & Order & \multicolumn{1}{c}{0\%} & \multicolumn{1}{c}{25\%} & \multicolumn{1}{c}{50\%} & \multicolumn{1}{c@{}}{75\%} \\
		\midrule
		\multirow{4}{*}{mean excess factor} 
		& NO & 13.28 & 21.92 & 36.67 & 61.79 \\
		& GH & 1.12 & 1.09 & 1.05 & 1.03 \\
		& BB & 1.12 & 1.08 & 1.04 & 1.03 \\
		& $\pi_A$ & 1.03 & 1.03 & 1.03 & 1.01 \\
		\midrule
		\multirow{4}{*}{cases above 10\%} 
		& NO & 294 & 296 & 294 & 264 \\
		& GH & 67 & 59 & 34 & 23 \\
		& BB & 67 & 52 & 32 & 20 \\
		& $\pi_A$ & 25 & 30 & 17 & 9 \\
		\bottomrule
	\end{tabular}
\end{table}

These deviations measure the work of the SBBU algorithm only if $W$ actually counts its trilaterations. To verify this, we implemented the algorithm of Section~\ref{sec:busca} and reconstructed the structures with the orders $\pi_A$ and $\pi_W$. Since the running time grows with $W$, we restricted this check to the instances with $W(\pi_A)\le10^7$, 1,016 in total. Both runs on \texttt{1G9L\_q00} terminated because the orientation of a nearly coplanar vertex could not be resolved numerically. We excluded this instance from the geometric validation. Across the remaining 1,015 instances, the observed number of trilaterations agreed with $f_r(U_r(\pi))$ in all 780,216 edge checks, and each check yielded a unique accepted assignment. This confirms that the implementation performs exactly the number of trilaterations given by the cost model, and that the search identifies a unique assignment at every edge. Among the 1,015 instances for which both reconstructions succeeded, the largest observed ratio $W(\pi_A)/W(\pi_W)$ was 4.99 for \texttt{5K6P} with no edges removed. Across all 2,000 instances, the largest predicted ratio was 26.52 for \texttt{5LSD} at 50\% removal. We excluded this instance from reconstruction because $W(\pi_A)$ exceeded $10^{11}$ trilaterations, well above the limit of $10^7$.

\section{Conclusion}\label{sec:conclusao}

We developed a polynomial-time algorithm for determining an optimal order of the pruning edges in the SBBU algorithm. The central observation is that the computational effort of a depth-first search depends on where the free links occur along the molecular chain. Accounting for this dependence led us to generalize the Interval Ordering Problem by assigning a separate cost function to each interval.

The resulting formulation admits an exact dynamic programming algorithm under nested superadditivity. This condition guarantees the existence of an optimal order respecting interval inclusion and restricts the number of candidate exposed sets to $O(m^2)$. For any fixed dimension $K$, the costs of the depth-first search in the SBBU algorithm satisfy this condition. We can therefore find an order of the $m$ pruning edges that minimizes the number of $K$-laterations in $O(m^4)$ arithmetic operations. In the homogeneous superadditive case of the IOP, the algorithm improves the running time bound of \citet{pawlowski2026computational} from $O(m^5)$ to $O(m^4)$ under the same assumption of constant-time cost evaluations.

For nondecreasing cost functions, we also characterized the conditions under which comparisons between nested pairs guarantee an optimal order respecting interval inclusion. The importance of comparing different cost functions is further illustrated by our NP-completeness result for the decision version of the HIOP with weighted quadratic costs, even in families where any two intervals are either disjoint or nested.

The computational experiments illustrate both the agreement and the differences between the two optimization criteria. Among the 2,000 instances derived from protein structures, 1,202 admitted an order that simultaneously minimized the number of assignments and the number of trilaterations. In 81 instances, however, even the best order among those minimizing the number of assignments required more than 10\% additional trilaterations according to the cost model. Across all 2,000 instances, the largest predicted ratio $W(\pi_A)/W(\pi_W)$ was 26.52. Among the 1,015 instances with successful reconstructions, the largest observed ratio was 4.99. An order minimizing the number of trilaterations directly was obtained in at most 0.18 seconds per instance.

Two questions concerning the complexity of the HIOP remain open. Our reduction for weighted quadratic costs, like those for the homogeneous case \citep{durr2012interval, pawlowski2026computational}, encodes the integers of a PARTITION instance in the interval lengths. It therefore leaves unresolved whether the problem is strongly NP-hard. A second question concerns the possibility of improving the quartic bound or establishing conditional lower bounds that preclude a smaller exponent, even in the homogeneous superadditive case \citep{pawlowski2026computational}.

\section*{Data and code availability}

The source code, benchmark instances, and complete experimental results are available in the accompanying repository \citep{souza2026hiop}.

\subsection*{Acknowledgments}

\FUNDINGSHORT

\section*{Conflicts of Interest}

\COMPETINGINTERESTS

\section*{Use of Generative AI}

\AIDECLARATION

\bibliographystyle{plainnat}
\bibliography{references}

\begin{thebibliography}{21}
\providecommand{\natexlab}[1]{#1}
\providecommand{\url}[1]{\texttt{#1}}
\expandafter\ifx\csname urlstyle\endcsname\relax
  \providecommand{\doi}[1]{doi: #1}\else
  \providecommand{\doi}{doi: \begingroup \urlstyle{rm}\Url}\fi

\bibitem[Berman et~al.(2000)Berman, Westbrook, Feng, Gilliland, Bhat, Weissig,
  Shindyalov, and Bourne]{berman2000protein}
Helen~M. Berman, John Westbrook, Zukang Feng, Gary Gilliland, T.~N. Bhat, Helge
  Weissig, Ilya~N. Shindyalov, and Philip~E. Bourne.
\newblock The {Protein Data Bank}.
\newblock \emph{Nucleic Acids Research}, 28\penalty0 (1):\penalty0 235--242,
  2000.
\newblock \doi{10.1093/nar/28.1.235}.

\bibitem[Cassioli et~al.(2015)Cassioli, G{\"u}nl{\"u}k, Lavor, and
  Liberti]{cassioli2015discretization}
Andrea Cassioli, Oktay G{\"u}nl{\"u}k, Carlile Lavor, and Leo Liberti.
\newblock Discretization vertex orders in distance geometry.
\newblock \emph{Discrete Applied Mathematics}, 197:\penalty0 27--41, 2015.
\newblock \doi{10.1016/j.dam.2014.08.035}.

\bibitem[Coope(2000)]{coope2000reliable}
I.~D. Coope.
\newblock Reliable computation of the points of intersection of $n$ spheres in
  $\mathbb{R}^n$.
\newblock \emph{ANZIAM Journal}, 42:\penalty0 C461--C477, 2000.
\newblock \doi{10.21914/anziamj.v42i0.608}.

\bibitem[Crippen and Havel(1988)]{crippen1988distance}
Gordon~M. Crippen and Timothy~F. Havel.
\newblock \emph{Distance Geometry and Molecular Conformation}.
\newblock Research Studies Press/Wiley, Taunton/New York, 1988.

\bibitem[{da Rocha} et~al.(2023){da Rocha}, Lavor, Liberti, and
  Malliavin]{darocha2023pseudo}
Wagner {da Rocha}, Carlile Lavor, Leo Liberti, and Th{\'e}r{\`e}se~E.
  Malliavin.
\newblock Pseudo-dihedral angles in proteins providing a new description of the
  {R}amachandran map.
\newblock In Frank Nielsen and Fr{\'e}d{\'e}ric Barbaresco, editors,
  \emph{Geometric Science of Information}, Lecture Notes in Computer Science,
  pages 511--519, Cham, 2023. Springer.
\newblock \doi{10.1007/978-3-031-38299-4_53}.

\bibitem[D{\"u}rr et~al.(2012)D{\"u}rr, Queyranne, Spieksma, Talla~Nobibon, and
  Woeginger]{durr2012interval}
Christoph D{\"u}rr, Maurice Queyranne, Frits C.~R. Spieksma, Fabrice
  Talla~Nobibon, and Gerhard~J. Woeginger.
\newblock The interval ordering problem.
\newblock \emph{Discrete Applied Mathematics}, 160\penalty0 (7--8):\penalty0
  1094--1103, 2012.
\newblock \doi{10.1016/j.dam.2011.12.020}.

\bibitem[Fu et~al.(2012)Fu, Niu, Zhu, Wu, and Li]{fu2012cdhit}
Limin Fu, Beifang Niu, Zhengwei Zhu, Sitao Wu, and Weizhong Li.
\newblock {CD-HIT}: accelerated for clustering the next-generation sequencing
  data.
\newblock \emph{Bioinformatics}, 28\penalty0 (23):\penalty0 3150--3152, 2012.
\newblock \doi{10.1093/bioinformatics/bts565}.

\bibitem[Gon{\c{c}}alves et~al.(2021)Gon{\c{c}}alves, Lavor, Liberti, and
  Souza]{goncalves2021new}
Douglas~S. Gon{\c{c}}alves, Carlile Lavor, Leo Liberti, and Michael Souza.
\newblock A new algorithm for the {${}^K$DMDGP} subclass of distance geometry
  problems with exact distances.
\newblock \emph{Algorithmica}, 83\penalty0 (8):\penalty0 2400--2426, 2021.
\newblock \doi{10.1007/s00453-021-00835-6}.

\bibitem[Karp(1972)]{karp1972reducibility}
Richard~M. Karp.
\newblock Reducibility among combinatorial problems.
\newblock In Raymond~E. Miller and James~W. Thatcher, editors, \emph{Complexity
  of Computer Computations}, pages 85--103. Plenum Press, New York, 1972.
\newblock \doi{10.1007/978-1-4684-2001-2_9}.

\bibitem[Lavor et~al.(2012{\natexlab{a}})Lavor, Lee, Lee-St.~John, Liberti,
  Mucherino, and Sviridenko]{lavor2012orders}
Carlile Lavor, Jon Lee, Audrey Lee-St.~John, Leo Liberti, Antonio Mucherino,
  and Maxim Sviridenko.
\newblock Discretization orders for distance geometry problems.
\newblock \emph{Optimization Letters}, 6\penalty0 (4):\penalty0 783--796,
  2012{\natexlab{a}}.
\newblock \doi{10.1007/s11590-011-0302-6}.

\bibitem[Lavor et~al.(2012{\natexlab{b}})Lavor, Liberti, Maculan, and
  Mucherino]{lavor2012discretizable}
Carlile Lavor, Leo Liberti, Nelson Maculan, and Antonio Mucherino.
\newblock The discretizable molecular distance geometry problem.
\newblock \emph{Computational Optimization and Applications}, 52:\penalty0
  115--146, 2012{\natexlab{b}}.
\newblock \doi{10.1007/s10589-011-9402-6}.

\bibitem[Li and Godzik(2006)]{li2006cdhit}
Weizhong Li and Adam Godzik.
\newblock Cd-hit: a fast program for clustering and comparing large sets of
  protein or nucleotide sequences.
\newblock \emph{Bioinformatics}, 22\penalty0 (13):\penalty0 1658--1659, 2006.
\newblock \doi{10.1093/bioinformatics/btl158}.

\bibitem[Liberti et~al.(2008)Liberti, Lavor, and Maculan]{liberti2008branch}
Leo Liberti, Carlile Lavor, and Nelson Maculan.
\newblock A branch-and-prune algorithm for the molecular distance geometry
  problem.
\newblock \emph{International Transactions in Operational Research},
  15:\penalty0 1--17, 2008.
\newblock \doi{10.1111/j.1475-3995.2007.00622.x}.

\bibitem[Liberti et~al.(2011)Liberti, Masson, Lee, Lavor, and
  Mucherino]{liberti2011number}
Leo Liberti, Beno{\^\i}t Masson, Jon Lee, Carlile Lavor, and Antonio Mucherino.
\newblock On the number of solutions of the discretizable molecular distance
  geometry problem.
\newblock In \emph{Combinatorial Optimization and Applications ({COCOA} 2011)},
  volume 6831 of \emph{Lecture Notes in Computer Science}, pages 322--342.
  Springer, 2011.
\newblock \doi{10.1007/978-3-642-22616-8_26}.

\bibitem[Liberti et~al.(2014)Liberti, Lavor, Maculan, and
  Mucherino]{liberti2014euclidean}
Leo Liberti, Carlile Lavor, Nelson Maculan, and Antonio Mucherino.
\newblock Euclidean distance geometry and applications.
\newblock \emph{SIAM Review}, 56:\penalty0 3--69, 2014.
\newblock \doi{10.1137/120875909}.

\bibitem[Pawlowski and Froese(2026)]{pawlowski2026computational}
Simeon Pawlowski and Vincent Froese.
\newblock Computational complexity of the interval ordering problem.
\newblock preprint, arXiv:2604.24237v3, 2026.

\bibitem[Saxe(1979)]{saxe1979embeddability}
James~B. Saxe.
\newblock Embeddability of weighted graphs in $k$-space is strongly {NP}-hard.
\newblock In \emph{Proceedings of the 17th Allerton Conference in
  Communications, Control, and Computing}, pages 480--489, 1979.

\bibitem[Souza et~al.(2023)Souza, Maia, and Lavor]{souza2023ordered}
Michael Souza, Nilton Maia, and Carlile Lavor.
\newblock The ordered covering problem in distance geometry.
\newblock In \emph{Bioinformatics Research and Applications ({ISBRA} 2023)},
  volume 14248 of \emph{Lecture Notes in Computer Science}, pages 255--266.
  Springer, 2023.
\newblock \doi{10.1007/978-981-99-7074-2_20}.

\bibitem[Souza et~al.(2024)Souza, Maia, Marques, and Lavor]{souza2024branch}
Michael Souza, Nilton Maia, R{\^o}mulo~S. Marques, and Carlile Lavor.
\newblock A branch-and-bound algorithm for the molecular ordered covering
  problem.
\newblock \emph{Journal of Computational Biology}, 31\penalty0 (6):\penalty0
  475--485, 2024.
\newblock \doi{10.1089/cmb.2024.0522}.

\bibitem[Souza et~al.(2026)Souza, {da Rocha}, and Lavor]{souza2026hiop}
Michael Souza, Wagner {da Rocha}, and Carlile Lavor.
\newblock Code, instances and experimental records of ``{Optimal Ordering of
  Distance Constraints in the DMDGP}''.
\newblock Zenodo, 2026.
\newblock URL \url{https://doi.org/10.5281/zenodo.25452466}.

\bibitem[W{\"u}thrich(1989)]{wuthrich1989protein}
Kurt W{\"u}thrich.
\newblock Protein structure determination in solution by nuclear magnetic
  resonance spectroscopy.
\newblock \emph{Science}, 243\penalty0 (4887):\penalty0 45--50, 1989.
\newblock \doi{10.1126/science.2911719}.

\end{thebibliography}

\end{document}